\documentclass[11pt,reqno]{amsart}
\usepackage[a4paper,margin=28mm]{geometry}
\usepackage[T1]{fontenc}
\usepackage[utf8]{inputenc}
\usepackage{lmodern,amssymb,mathtools}
\usepackage{microtype}
\usepackage{xurl}
\usepackage[colorlinks=true,linkcolor=blue,citecolor=blue,urlcolor=blue,
  pdftitle={Algebraic approximation of minimal Kähler varieties}]{hyperref}
\usepackage{bookmark}
\newtheorem{theorem}{Theorem}[section]
\newtheorem{proposition}[theorem]{Proposition}
\newtheorem{definition}[theorem]{Definition}
\newtheorem{lemma}[theorem]{Lemma}
\newtheorem{claim}[theorem]{Claim}

\theoremstyle{remark}
\newtheorem{remark}[theorem]{Remark}
\numberwithin{equation}{section}

\newcommand{\OO}{{\mathcal{O} }}

\author{Christopher Hacon} \address{Department of Mathematics\\ University of Utah\\ 155 S 1400 E\\ Salt Lake City, Utah 84112} \email{hacon@math.utah.edu}
\thanks{Christopher Hacon was partially supported by the NSF research grants no: DMS-2301374, DMS-2601582. }
\author{Pengchao Wang} 
\address{Academy of Mathematics and Systems Science, Chinese Academy of Sciences,}
\email{wangpengchao26@mails.ucas.ac.cn}
\title{Algebraic approximation of minimal models of K\"ahler varieties}
\date{November 23, 2026}
\subjclass[2020]{32J27, 32G05, 14J10, 32S45}
\keywords{K\"ahler varieties, algebraic approximation, canonical singularities,
abundance, locally trivial deformations}
\begin{document}
\begin{abstract}
We show that if $X$ is a normal compact K\"ahler variety with canonical singularities and nef canonical divisor, then $X$ admits an algebraic approximation.   
We also show the existence of a thirteen-dimensional compact K\"ahler variety with log canonical singularities and trivial canonical bundle which has no algebraic approximation.
\end{abstract}
\maketitle
\setcounter{tocdepth}{1}
\tableofcontents

\section{Introduction}\label{sec:introduction}

Projective varieties and K\"ahler varieties share many important features and it is natural to wonder how far K\"ahler varieties are from being projective. In particular it is natural to ask if all K\"ahler varieties are limits of projective varieties. Typical examples include complex tori and K3 surfaces. In both cases, the projective objects correspond to a dense subset consisting of countably many closed subvarieties of the corresponding moduli spaces. 
By a result of Kodaira it is known that this phenomenon holds in dimension 2: every smooth compact K\"ahler surface has an
algebraic approximation \cite[Theorem~16.1]{Kod63}. Kodaira also conjectured a similar behaviour in higher dimensions, however 
Voisin constructed compact K\"ahler manifolds which do not have the homotopy
type of a projective manifold \cite[Theorem~2]{Voi04}.  Such examples exist
in all dimensions greater or equal to four. Subsequently, Voisin also constructed obstructions to the birational version of the Kodaira problem
\cite{Voi06}. On the positive side, by work of Graf, Lin and others, it is known that Kodaira's conjecture holds in dimension 3 (see \cite{Gra18}, \cite[Corollary 1.4]{Lin24}). In view of Voisin's counter-examples, it is natural to wonder what happens for minimal varieties. Peternell conjectures 
 that every minimal compact K\"ahler variety admits
an algebraic approximation (see \cite[Conjecture~1.1]{GS21}).  
By work of Bakker–Guenancia–Lehn, this conjecture is known to hold for $K$-trivial varieties with log terminal singularities, in any dimension (see \cite[Theorem B]{BGL22}). In view of recent results on the K\"ahler minimal model program (\cite{HX26}, \cite{HW26}), it is known that every compact K\"ahler variety $X$ with canonical singularities is birational to a Mori fiber space $X'\to Z$ (when $K_X$ is not pseudo-effective) or to a good minimal model $X'\to Z:={\rm Proj}(R(K_X))$ (when $K_X$ is pseudo-effective). Note that in the latter case it follows from the canonical bundle formula that ${\rm Proj}(R(K_X))$ is a projective variety of log general type and general fibers of $X'\to {\rm Proj}(R(K_X))$ are $K$-trivial. 
Therefore, the building blocks of K\"ahler varieties are Fano varieties, $K$-trivial varieties, and varieties of log general type.
Since Fano varieties and varieties of log general type are projective, and $K$-trivial varieties can be algebraically approximated, then all of the building blocks for K\"ahler varieties satisfy Kodaira's conjecture.
On the other hand, Voisin's counter-examples show that just because the building blocks can be algebraically approximated, that does not imply that the same holds for the total space.
In this paper we verify a conjecture  of Peternell's showing that any compact K\"ahler minimal model can be algebraically approximated. It also follows that any compact K\"ahler variety with canonical singularities and non-negative Kodaira dimension $\kappa (X)\geq 0$ can be algebraically approximated up to birational equivalence.

\begin{definition}
Let $X$ be a compact complex space.  An \emph{algebraic approximation} of $X$ is a proper flat deformation $\pi\colon\mathcal X\to(S,0)$, with $\mathcal X_0\simeq X$, such that $0$ belongs to the closure of the set of parameters $s$ with projective fiber $\mathcal X_s$.  
We call the approximation \emph{strong} if the projective fibers are dense in a sufficiently small representative of $(S,0)$.  
 A deformation is \emph{locally trivial} if, near every point of the central fiber, it is analytically isomorphic to the product of a neighbourhood of that point and the germ of the parameter space.
\end{definition}
\begin{theorem}\label{thm:main}
Every normal compact K\"ahler variety with canonical singularities and nef canonical divisor admits a strong locally trivial algebraic
approximation 
over a smooth analytic germ $\pi\colon\mathcal X\to(S,0)$.
\end{theorem}
It is then natural to ask if one can extend the above result to log canonical singularities, the full class of singularities allowable by the minimal model program. This turns out not to be the case and we have the following.
\begin{theorem}\label{thm:lc-counterexample}
There exists a $13$-dimensional normal compact K\"ahler variety $X$ with log canonical singularities and trivial canonical bundle which does not admit an algebraic approximation. 
That is, for every proper flat deformation of $X$, all sufficiently nearby fibers are not projective.
\end{theorem}
\subsection{Sketch of the proof}
The idea behind the proof of Theorem \ref{thm:main} is the following.
By K\"ahler abundance (see \cite[Corollary 1.2]{HW26}) since $K_X$ is nef, it is semiample 
and so there is a contraction morphism $f\colon X\to Z$ onto a normal
projective variety, an integer $m>0$, and an ample line bundle $H$ on
$Z$ such that
\(\omega_X^{[m]}\simeq f^*H.\)
We will prove the following stronger result that immediately implies Theorem \ref{thm:main}.
\begin{theorem}\label{thm:relative-approximation}
Let $X$ be a normal compact K\"ahler variety with canonical singularities,
and $f\colon X\to Z$ a surjective morphism with connected fibers
onto a normal projective variety.  Suppose that
$\omega_X^{[r]}\simeq f^*L$ for some integer $r>0$ and some line bundle
$L$ on $Z$.  Then $X$ has a strong locally trivial algebraic
approximation $\mathcal X\to(S,0)$ over a smooth analytic germ, together
with a morphism $F\colon\mathcal X\to Z$ whose restriction to
$\mathcal X_0$ is $f$.
\end{theorem}

We briefly explain the main ideas of the proof of Theorem~\ref{thm:relative-approximation}. Using contraction with a K\"ahler class, we identify the sheaves of vertical reflexive multivectors with the higher direct images of the structure sheaf (see Lemma \ref{lem:vertical-contraction}).
We then construct a locally trivial deformation of $X$ over a smooth base which preserves the morphism to $Z$ and whose Kodaira--Spencer image contains the classes corresponding to vertical vector fields and vertical bivectors (see Proposition \ref{prop:translation-poisson}). 
The main point of the construction is that the obstructions to gluing the Hamiltonian automorphisms can be eliminated using the surjectivity of the natural map $H^2(X,\mathbb C)\to H^2(X,\mathcal O_X)$ (see the proof of Proposition \ref{prop:translation-poisson}).

Using the Leray spectral sequence, we show that contraction with the K\"ahler class maps these deformation directions surjectively onto
\[  H^2(X,\mathcal O_X)/f^*H^2(Z,\mathcal O_Z) \]
(see Lemma \ref{lem:relative-surjectivity}).
It follows that for a dense set of parameters, a resolution of the corresponding fiber admits a rational cohomology class whose $(1,1)$ part is K\"ahler and whose $(2,0)$ and $(0,2)$ parts are pulled back from the base. 
Using integration along the fibers and the projectivity of $Z$, we construct a rational K\"ahler class on a resolution of the fiber and hence show that the fiber is projective (see the proof of Proposition \ref{prop:relative-criterion}).
Theorem~\ref{thm:main} follows by applying Theorem~\ref{thm:relative-approximation} to the morphism defined by a sufficiently divisible multiple of $K_X$.

Theorem~\ref{thm:lc-counterexample} is proved in
Section~\ref{sec:lc-counterexample}.
The construction is inspired by the examples of
Voisin and Graf--Schwald \cite{Voi04,Voi06,GS20}.
Using rigid Calabi--Yau cone singularities, we
construct a log canonical compact K\"ahler variety
$X$ whose canonical divisor is trivial and whose
small deformations are all locally trivial.
By considering suitable blow-ups of an \'etale
double cover of $X$, we show that the classes of
two Poincar\'e line bundles remain of type $(1,1)$
on a suitable subspace of any projective deformation.
As in the examples of Voisin, this gives a rational
Hodge structure which does not admit a polarization,
a contradiction.
In particular, $X$ does not admit an algebraic
approximation.

\subsection*{Notations and conventions}
In this paper, all varieties are irreducible and reduced, and all morphisms are complex analytic unless otherwise stated. We identify projective varieties  with their analytifications. 
If $X$ is  a normal variety, then $\omega_X^{[m]}=(\omega_X^{\otimes m})^{**}$
is the $m$-th reflexive power of the canonical sheaf. Nefness is understood in the metric/analytic sense. We recall the following result about abundance for K\"ahler varieties.
\begin{lemma}\label{lem:abundance-reduction}
Let $X$ be a normal compact K\"ahler variety with canonical singularities. If $K_X$ is nef, then it is semiample.  
In particular, there exists a normal projective variety $Z$, a surjective morphism $f\colon X\to Z$ with connected fibers, an integer $m>0$, and an ample line bundle $H$ on $Z$ such that $\omega_X^{[m]}\simeq f^*H$.
\end{lemma}
\begin{proof}
Since $K_X$ is nef, it is pseudo-effective and so by \cite[Corollary~1.2]{HW26}, $X$ has a good minimal model $Y$. It is well known that if $X$ has a good minimal model, then all minimal models are good (see the arguments in \cite[Lemma 2.4]{HX13}) and in particular $X$ is a good minimal model and $K_X$ is semiample. 
\end{proof}

\section{Vertical tensors and higher direct images}\label{sec:vertical}

Let $X$ be a normal $n$-dimensional compact K\"ahler space with canonical singularities,  $f:X\to Z$ a surjective morphism with connected fibers to a normal $m$-dimensional projective variety, such that
\begin{equation}\label{eq:canonical-pullback}  \omega_X^{[r]}\simeq f^*L \end{equation}
for some integer $r>0$ and a line bundle $L$ on $Z$.
Let $\omega$ be a K\"ahler form on $X$, and denote by $\kappa\in H^1(X,\Omega_X^1)$ the corresponding class constructed as follows. Locally on an open cover \(\{U_i\}\) we have smooth real-valued potentials \(\varphi_i\) such that \(\omega|_{U_i}=i\partial\bar\partial\varphi_i.\)
On the overlaps \(U_i\cap U_j\), we have \(h_{ij}:=\varphi_j-\varphi_i,\) where \(i\partial\bar\partial h_{ij}=0.\)
It follows that \(h_{ij}\) is pluriharmonic (see \cite[\S 6]{BGL22})and we can write \(h_{ij}=\operatorname{Re}(g_{ij}),
\) with \( g_{ij}\in\mathcal O_X.
\)
Define
\[ \alpha_{ij}:=\frac12\,dg_{ij}=\partial(\varphi_j-\varphi_i).\]
It is easy to see that \(\alpha_{ij}+\alpha_{jk}+\alpha_{ki}=0\) and therefore \(\{\alpha_{ij}\}\) is a Čech \(1\)-cocycle, and so \(\kappa=[\{\alpha_{ij}\}]\in H^1(X,\Omega_X^1).\)
If \(\Omega_X^1\longrightarrow\Omega_X^{[1]}:=(\Omega ^1_X)^{**}\) is the natural map to the reflexive hull,  abusing notation, we identify it with the image  $\kappa\in H^1(X,\Omega_X^{[1]})$. 
Let $\mathcal T_f^{[q]}\subset \mathcal T_X^{[q]}=(\wedge ^q T_X)^{**}$ denote the coherent sheaf of reflexive $q$-vectors which are vertical on the regular submersion locus of $f$. 
Equivalently, these are $q$-vectors  which vanish when contracted with differentials pulled back from $Z$. 
In particular, $\mathcal T_f^{[1]}=T_{X/Z}:= \mathcal Hom_{\mathcal O_X}    \bigl(\Omega^1_{X/Z},\mathcal O_X\bigr)$.
We have induced morphisms defined by cup product and contraction with $\kappa$, $C_1(v)=[\{\alpha_{ij}(v)\}]$ and 
\begin{equation}\label{eq:vertical-contraction}   C_q:f_*\mathcal T_f^{[q]}\longrightarrow R^qf_*\mathcal O_X, \qquad P\longmapsto\langle P,\kappa^{\wedge q}\rangle\qquad (1\leq q\leq n-m). \end{equation}

\begin{lemma}\label{lem:vertical-contraction}
The sheaves $R^qf_*\mathcal O_X$ are torsion-free, and the morphisms $C_q$ are isomorphisms.
\end{lemma}

\begin{proof}
The claim is local on $Z$ and so for any point $z\in Z$ we choose a sufficiently small Stein neighbourhood $z\in U\subset Z$ on which $L$ is trivial $L\cong \OO _U$. 
By \eqref{eq:canonical-pullback}, $\omega _{X_U}^{[r]}\cong \OO _U$ and so the canonical cyclic cover
\[p:X'\longrightarrow X_U:=f^{-1}(U) \]
is finite and quasi-\'etale, with $\omega_{X'}\simeq\mathcal O_{X'}$.
Thus $X'$ is Gorenstein and klt, and in particular it has canonical singularities.
Choose a nowhere-vanishing section \(\Omega\) of the reflexive canonical sheaf \(\omega_{X'}\),  and a projective resolution $\mu:M\to X'$ which is an isomorphism over $X'_{\rm reg}$.
Write $f'=f\circ p$ and $h=f'\circ\mu$.
Since $X'$ has rational  singularities $R\mu_*\mathcal O_M\simeq\mathcal O_{X'}$, and by Grauert--Riemenschneider vanishing we have \(R\mu_*\omega_M\simeq\omega_{X'}.\)
Multiplication by $\Omega$ therefore identifies $R^qf'_*\mathcal O_{X'}$ with $R^qh_*\omega_M$.
Since $\mu$ is projective, then $M$ is also K\"ahler. 
 The sheaves $R^qf'_*\mathcal O_{X'}$ are torsion-free (see \cite[Theorem~II]{Tak95}), and so, taking invariants under the cyclic group shows that the sheaves $R^qf_*\mathcal O_X$ are also torsion free.
Therefore, if $q>\dim X-\dim Z$, these sheaves vanish. We may thus assume $q\leq\dim X-\dim Z$.

We will first prove the isomorphisms $C_q$ on the cover and then descend these isomorphisms to $X$.
Let $\theta$ be a K\"ahler form on $M$ and set $\eta_\varepsilon=(p\circ\mu)^*\omega+\varepsilon\theta$, where $\varepsilon\geq 0$.
For any open subset $V\subseteq U$, set $M_V=h^{-1}(V)$ and $X'_V=(f')^{-1}(V)$.
If $v\in H^0(V,f'_*\mathcal T_{f'}^{[q]})$, then by \cite[Theorem~1.4 and Corollary~1.8]{KS21}, the form $\iota_v\Omega$ extends to a holomorphic $(n-q)$-form \(\alpha_v\in H^0(M_V,\Omega_M^{n-q}|_{M_V}).\)
Taking the wedge product with $\eta_\varepsilon^q$ and passing to cohomology defines a morphism of
coherent sheaves
\[ L_\varepsilon:f'_*\mathcal T_{f'}^{[q]}     \longrightarrow R^qf'_*\mathcal O_{X'}, \qquad  v \longmapsto \alpha_v \longmapsto [\eta_\varepsilon^q\wedge\alpha_v] = L_\varepsilon(v). \]
Indeed, for any Stein open subset $V\subseteq U$,
using the trivialization $\omega_{X'}\simeq\mathcal O_{X'}$,
we have
\[  H^q(M_V,\omega_{M_V})  \simeq H^q(X'_V,\omega_{X'_V})  \simeq H^q(X'_V,\mathcal O_{X'_V})  \simeq H^0(V,R^q f'_*\mathcal O_{X'}), \]
and these identifications are compatible with restriction.
\begin{claim}     The morphism $L_\varepsilon$ is surjective for every     $\varepsilon>0$. \end{claim}
\begin{proof}Let $\tau\colon U\to D$ be a finite morphism to a polydisc and let $g=\tau\circ h$. 
Since $D$ is Stein, we have \(H^0(D,R^qg_*\omega_M)\simeq H^q(M,\omega_M).\)
By \cite[Theorem~5.2(i)]{Tak95}, for every class $c\in H^q(M,\omega_M)$ there exists a holomorphic form $\alpha\in H^0(M,\Omega_M^{n-q})$ such that \(c=[\eta_\varepsilon^q\wedge\alpha]. \)
Moreover, by \cite[Theorem~5.2(ii)]{Tak95}, on the submersion locus of $g$ we may write
\[    \alpha=\sigma\wedge g^*(dt_1\wedge\cdots\wedge dt_m), \]
where $t_1,\ldots,t_m$ are coordinates on $D$ and $\sigma$ is a holomorphic relative $(n-m-q)$-form (see also \cite[pp.~145--146, Step~2]{MT09}).

Identifying $X'_{\rm reg}$ with its inverse image in $M$, let $v$ be the holomorphic $q$-vector on $X'_{\rm reg}$ determined by
\(\iota_v\Omega=\alpha|_{X'_{\rm reg}}. \)
By the above expression for $\alpha$, over the dense open subset where $g$ is a submersion and $\tau$ is \'etale, $v$ is vertical with respect to $f'$. 
 Thus $v$ extends uniquely to a section of $\mathcal T_{f'}^{[q]}$.
Since the holomorphic extension of $\iota_v\Omega$ to $M$ coincides with $\alpha$, the image of $v$ under $\tau_*L_\varepsilon$ corresponds to $c$ under the
identifications above.

This proves that $\tau_*L_\varepsilon$ is surjective.
Since $\tau$ is finite, $\tau_*$ is exact and faithful on coherent sheaves, and hence $L_\varepsilon$ is surjective.
\end{proof}
We will now show that $L_\varepsilon$ is injective for every $\varepsilon\geq 0$. 
Let $z\in U$ be a general point, so that $\mu_z\colon M_z\to X'_z$ is a resolution of the corresponding fiber.
Choose a local nowhere vanishing top form $\tau$ on the base $U$.
Writing the holomorphic extension of $\iota_v\Omega$ to $M$ locally as $\widetilde\lambda_v\wedge h^*\tau$, we obtain a holomorphic $(n-m-q)$-form $\lambda_v=\widetilde\lambda_v|_{M_z}$ on $M_z$. 
Note that $\lambda_v\neq 0$ whenever $v|_{X'_z}\neq 0$.
The form
\[
  i^{(d-q)^2}\lambda_v\wedge\overline{\lambda_v}  \wedge\eta_\varepsilon^q,   \qquad d=\dim M_z, \]
is nonnegative for every $\varepsilon\geq 0$ and is strictly positive wherever $\lambda_v$ is nonzero and
$\eta_\varepsilon|_{M_z}$ is positive definite.
Moreover, since $\eta_0|_{M_z}$ is positive definite on the
dense open subset where $\mu$ is an isomorphism and the finite
cover $p$ is \'etale, the integrand is strictly positive on
a nonempty open subset.
It follows that \[  [\eta_\varepsilon^q|_{M_z}\wedge\lambda_v]\neq 0   \quad\text{in } H^q(M_z,\omega_{M_z})\qquad {\rm for\ every}\ \varepsilon\geq 0. \]
This implies that for every $\varepsilon\geq 0$, $L_\varepsilon$ is generically injective (cf.\ \cite[Claim~4.5]{GS21}), and since $f'_*\mathcal T_{f'}^{[q]}$ is torsion-free, then $L_\varepsilon$ is injective. 
Combining this with the
surjectivity proved above, we conclude that $L_\varepsilon$ is an isomorphism for every $\varepsilon>0$.

It follows that $L_0$ is generically an isomorphism, and hence the cokernel for $L_0$ is a torsion sheaf. Fix $\varepsilon_1>0$ and write
\[   B_\varepsilon:=L_{\varepsilon_1}^{-1}L_\varepsilon    \in\operatorname{End}(f'_*\mathcal T_{f'}^{[q]}).\]
Since $U$ is normal and $f'_*\mathcal T_{f'}^{[q]}$ is torsion-free, then this sheaf is locally free on the complement of a subset of codimension at least two.
Therefore, the coefficients of the characteristic polynomial of $B_\varepsilon$, defined on the locally free locus, extend to holomorphic functions on $U$ and depend polynomially on $\varepsilon$.
Since $\det B_\varepsilon$ is polynomial in $\varepsilon$
with holomorphic coefficients on $U$, and these coefficients are bounded on compact subsets of $U$, 
it follows that $\det B_\varepsilon$ converges uniformly on compact subsets to $\det B_0$ as $\varepsilon$ goes to 0.

For $\varepsilon>0$, the endomorphism $B_\varepsilon$ is an isomorphism, and hence $\det B_\varepsilon$ is a unit.
By what we have seen above, $\det B_0$ is generically nonzero.
Since $\det B_0$ defines a holomorphic function on the normal variety $U$, it follows that the zero locus of $\det B_0$ has pure codimension one and hence  if it is not empty, then it must contain a prime divisor $D$.
Restricting to a small disc which is transverse to $D$, we obtain a sequence of nowhere vanishing holomorphic
functions converging uniformly on compact subsets to a holomorphic function with an isolated zero. This contradicts Hurwitz's theorem and therefore $\det B_0$ is a unit.

By the Cayley--Hamilton theorem, $B_0$ admits a polynomial inverse on the locally free locus, with coefficients that are holomorphic on $U$. 
Since $f'_*\mathcal T_{f'}^{[q]}$ is torsion-free, the identities defining this inverse hold everywhere on $U$.
It follows that $B_0$ is an isomorphism, and hence so is $L_0$.

Finally, let $\{\beta_{i_0\ldots i_q}\}$ be the \v{C}ech
cocycle representing $\kappa^{\wedge q}$ obtained by taking
wedge products of the forms $\alpha_{ij}$.
By the standard exterior algebra identity, for each component
$\beta=\beta_{i_0\ldots i_q}$, we have on $X'_{\rm reg}$
\[
 p^*\beta\wedge\iota_v\Omega
 =\pm\langle v,p^*\beta\rangle\,\Omega.
\]
Passing to cohomology gives $L_0=c_qC_q$, where $c_q$ is
a nonzero constant depending only on the normalization of
the contraction and wedge products.
Since $L_0$ is an isomorphism, so is $C_q$.
Since this identification is equivariant with respect to
the action of the cyclic covering group,
\eqref{eq:vertical-contraction} follows by taking invariants.

\end{proof}

\begin{lemma} \label{lem:commuting-tensors}
For any open subset $U\subseteq Z$ and any
\[P\in H^0(U,f_*\mathcal T_f^{[p]}),\qquad  Q\in H^0(U,f_*\mathcal T_f^{[q]}), \qquad (p,q\geq 1)\]
we have that $[P,Q]=0$, where $[-,-]$ denotes the Schouten bracket.
In particular, local sections of $f_*T_{X/Z}$ commute with each other and preserve local sections of $f_*\mathcal T_f^{[2]}$, and local sections of $f_*\mathcal T_f^{[2]}$ commute under the Schouten bracket.
\end{lemma}

\begin{proof}
We first show that if $F$ is a normal compact K\"ahler variety with canonical singularities such that $K_F\sim_{\mathbb Q}0$, then the Schouten bracket of any two reflexive holomorphic multivectors on $F$ is zero.

Passing to the canonical cyclic cover, which is finite and quasi-\'etale, we may assume that $\omega_F\simeq\mathcal O_F$. 
Let $\Omega$ be a nowhere vanishing section of $\omega_F$, then contraction with $\Omega$ induces isomorphisms
\[  \mathcal T_F^{[k]}\longrightarrow  \Omega_F^{[\dim F-k]},\qquad  R\longmapsto\iota_R\Omega. \]
By \cite[Theorem~1.4 and Corollary~1.8]{KS21}, every reflexive holomorphic differential form on $F$ extends to a holomorphic differential form on a projective resolution of $F$. 
Since this resolution is a compact K\"ahler manifold, every such form is closed. In particular, for every global reflexive holomorphic multivector $R$ on $F$, we have \(d(\iota_R\Omega)=0 \) on $F_{\rm reg}$.

Let $P$ and $Q$ be reflexive holomorphic multivectors of degrees $p$ and $q$, respectively.
Recall that on $F_{\rm reg}$  the generalized Cartan formula gives
\[  \iota_{[P,Q]}=[\mathcal L_P,\iota _Q]=[[\iota_P,d],\iota_Q], \]
up to the sign determined by the convention for the Schouten bracket, where the brackets on the right hand side are graded commutators.
It follows that $\iota_{[P,Q]}\Omega$ is a linear combination of 
\[\iota_Pd(\iota_Q\Omega),\qquad d(\iota_P\iota_Q\Omega),\qquad \iota_Q\iota_Pd\Omega,\qquad \iota_Qd(\iota_P\Omega).\]
These terms vanish, since $\Omega$, $\iota_P\Omega$, $\iota_Q\Omega$, and $\iota_P\iota_Q\Omega$ are closed holomorphic forms on $F_{\rm reg}$.
It follows that $\iota_{[P,Q]}\Omega=0$. Since contraction with $\Omega$ is injective, we conclude that $[P,Q]=0$.

We now return to the morphism $f\colon X\to Z$.
Let $U\subseteq Z$ be an open subset and let
\[  P\in H^0(U,f_*\mathcal T_f^{[p]}),\qquad  Q\in H^0(U,f_*\mathcal T_f^{[q]}). \]
For a general point $z\in U$, the fiber $X_z$ is a normal compact K\"ahler variety with canonical singularities and, by (2.1), $K_{X_z}\sim_{\mathbb Q}0$.

The restrictions of $P$ and $Q$ to the regular submersion locus of $X_z$ extend uniquely to reflexive holomorphic multivectors on $X_z$, since the complement of this locus has codimension at least two in $X_z$.
By the preceding argument, we have \([P|_{X_z},Q|_{X_z}]=0.\)
Since $P$ and $Q$ are vertical, their Schouten bracket involves only derivatives in the fiber directions. Hence, on the regular submersion locus of $f$, we have
\([P,Q]|_{X_z}=[P|_{X_z},Q|_{X_z}]=0.\)
It follows that $[P,Q]$ vanishes on a dense open subset of $f^{-1}(U)$, and hence vanishes identically on $f^{-1}(U)$.
\end{proof}

\section{Deformations over the fixed base}
\label{sec:deformations}

We retain the notation of Theorem~1.4. In particular, $f\colon X\to Z$ is a surjective morphism with connected fibers, $\omega$ is a K\"ahler class on $X$, and $\kappa\in H^1(X,\Omega_X^{[1]})$ is the class corresponding to $\omega$.
We construct locally trivial deformations of $X$ over the fixed base $Z$ by combining two types of deformations. 
The first kind of deformations are obtained by integrating vertical vector fields and the second kind of deformations are obtained by integrating Hamiltonian vector fields associated to vertical Poisson bivectors.

\subsection{A cohomological observation}

\begin{lemma}\label{lem:cohomological-surjectivity}
Let $X$ be a normal compact K\"ahler space with rational singularities. Then the natural map
\(H^2(X,\mathbb C)\longrightarrow H^2(X, \mathcal O_X) \) is surjective. \end{lemma}

\begin{proof}
This follows from \cite[Lemma~2.2 and Corollary~2.3]{BL21}.
\end{proof}

We will use the following consequence of Lemma~\ref{lem:cohomological-surjectivity}.
Let $\mathcal U$ be an open cover of $X$, let $I$ be a finite-dimensional complex vector space, and let \(b\in\check Z^2(\mathcal U,\mathcal O_X\otimes I) \) be a Čech \(2\)-cocycle.
After passing to a refinement $\mathcal U'$ of $\mathcal U$, there exist elements
\[  k\in\check C^1(\mathcal U',\mathcal O_X\otimes I),  \qquad \gamma\in\check Z^2(\mathcal U',\mathbb C_X\otimes I) \]
such that
\begin{equation}\label{eq:constant-correction}  b|_{\mathcal U'}+\delta k=\gamma. \end{equation}
Indeed, by Lemma~\ref{lem:cohomological-surjectivity}, the class of $b$ in $H^2(X,\mathcal O_X)\otimes I$ is the image of a class in $H^2(X,\mathbb C)\otimes I$.
The assertion then follows from the description of sheaf cohomology as the direct limit of \v Cech cohomology over refinements of open covers.
Since $X$ is compact, we may take $\mathcal U'$ to be a finite Stein cover.
By choosing locally constant \v Cech cocycles lifting a basis of $H^2(X,\mathcal O_X)$ and passing to a common finite Stein refinement, we may assume that \eqref{eq:constant-correction} holds on a fixed cover,
independently of $I$ and $b$.

\subsection{Translation and Poisson directions}

\begin{proposition}\label{prop:translation-poisson}
There is a locally trivial deformation \(\pi\colon\mathcal X\longrightarrow(S,0)\) over a smooth analytic germ and a holomorphic map $F\colon\mathcal X\to Z$ extending $f$ whose Kodaira--Spencer map has image containing both the image of the natural map
\[ H^1(Z,f_*T_{X/Z})\longrightarrow H^1(X,T_X) \]
and the images in $H^1(X,T_X)$ of the classes
\[ P^\sharp\kappa\in H^1(X,T_{X/Z}), \qquad P\in H^0(X,\mathcal T_f^{[2]}).\]
\end{proposition}

\begin{proof}
By Lemma~2.3, local sections of $f_*T_{X/Z}$
commute with each other and preserve the global vertical bivectors, and the Schouten bracket of any two global vertical bivectors is zero.

\medskip
\noindent
{\it Step 1. Construction of the translation family.}

Set $a=h^1(Z,f_*T_{X/Z})$ and choose a finite Stein open cover $\mathcal U=\{U_i\}$ of $Z$. For $1\leq k\leq a$, choose additive \v Cech cocycles
\[ v_{ij}^{(k)} \in H^0(U_i\cap U_j,f_*T_{X/Z})\]
whose cohomology classes form a basis of
$H^1(Z,f_*T_{X/Z})$.

We consider $S_{\rm tr}\subseteq\mathbb C^a$ a sufficiently small polydisc centered at the origin (here "tr" stands for translations). For any point $u=(u_1,\ldots,u_a)\in S_{\rm tr}$ we let
\[ v_{ij}(u)=\sum_{k=1}^a u_kv_{ij}^{(k)}, \qquad \varphi_{ij}(u)=\exp(v_{ij}(u)) \]
be the corresponding vertical vector fields on $f^{-1}(U_i\cap U_j)$, and the corresponding flows at time one.

After shrinking the open sets $U_i$ and the parameter space $S_{\rm tr}$, by properness of $f$, we may assume that these flows are defined on $f^{-1}(U_i\cap U_j)$ for every $u\in S_{\rm tr}$.
Since the vector fields are vertical, the
corresponding flows preserve the fibers of $f$.

By Lemma~2.3, the vector fields $v_{ij}(u)$ commute.
The additive \v Cech cocycle identities therefore imply that
\[  \varphi_{ij}(u)\circ\varphi_{j\ell}(u)  =  \exp(v_{ij}(u)+v_{j\ell}(u))  =  \varphi_{i\ell}(u). \]
Gluing the products $f^{-1}(U_i)\times S_{\rm tr}$ via the isomorphisms \((x,u)\longmapsto(\varphi_{ij}(u)(x),u),\) we obtain a locally trivial deformation
\[  \pi_{\rm tr}\colon\mathcal X_{\rm tr}  \longrightarrow S_{\rm tr} \]
and a morphism $F_{\rm tr}\colon\mathcal X_{\rm tr}\to Z$ extending $f$. By construction, the resulting family is proper and locally
trivial over $Z$. 

Differentiating the transition maps at $u=0$, we see that the Kodaira--Spencer map sends $\partial/\partial u_k$ to the class represented by the cocycle $\{v_{ij}^{(k)}\}$. In particular, its image contains the image of the natural map
\[  H^1(Z,f_*T_{X/Z})\longrightarrow H^1(X,T_X). \]

We claim that every global vertical bivector $P\in H^0(X,\mathcal T_f^{[2]})$ extends to a relative vertical bivector $\mathcal P$ on $\mathcal X_{\rm tr}$. By Lemma~2.3, we have \(\mathcal L_{v_{ij}(u)}P=[v_{ij}(u),P]=0,\) and so the flow of $v_{ij}(u)$ preserves $P$, and therefore $\varphi_{ij}(u)^*P=P$. 
Therefore the bivectors induced by $P$ on  
$f^{-1}(U_i)\times S_{\rm tr}$ are compatible with the
transition isomorphisms over $Z\times S_{\rm tr}$ and
hence they glue to a relative vertical bivector
$\mathcal P$ on $\mathcal X_{\rm tr}$, whose restriction to the central fiber is $P$.

\medskip
\noindent
{\it Step 2. Hamiltonian automorphisms.}

Let $P_1,\ldots,P_h$ be a basis of $H^0(X,\mathcal T_f^{[2]})$ and let
\(\mathcal P_1,\ldots,\mathcal P_h\in H^0\!\left(\mathcal X_{\rm tr}, \mathcal T_{(\pi_{\rm tr},F_{\rm tr})}^{[2]}\right) \)
be the corresponding relative vertical bivectors constructed in Step~1, so that $\mathcal P_i|_X=P_i$.
We introduce parameters $t_1,\ldots,t_h$ and set
\[ R_N= \mathbb C[u_1,\ldots,u_a,t_1,\ldots,t_h]/ (u,t)^{N+1}.\]
Let $\mathfrak m_N$ denote the maximal ideal of $R_N$ and let $\mathcal X_N$ be the pullback of the translation family \(\pi_{\rm tr}\colon\mathcal X_{\rm tr}\longrightarrow S_{\rm tr}\) via the morphism $\operatorname{Spec}R_N\to S_{\rm tr}$.

Since the Schouten bracket of any two of the $P_i$ is zero, the same holds for their extensions $\mathcal P_i$. 
In particular, the relative vertical bivector
\[  \Pi_N=\sum_{\ell=1}^h t_\ell\mathcal P_\ell|_{\mathcal X_N} \in H^0\!\left(\mathcal X_N,
\mathfrak m_N\mathcal T_{(\pi_N,F_N)}^{[2]}\right)\]
satisfies $[\Pi_N,\Pi_N]=0$.
Thus the formula
\[ \{g,h\}_N:=\Pi_N(dg,dh), \]
where $d$ denotes the relative exterior differential over $R_N$, defines an $R_N$-bilinear skew-symmetric biderivation satisfying the Jacobi identity, and hence a Poisson bracket on $\mathcal O_{\mathcal X_N}$.

Let \(\Pi_N^\sharp\colon \Omega^1_{\mathcal X_N/R_N}\longrightarrow \mathcal T_{(\pi_N,F_N)}\) denote contraction with $\Pi_N$, so that \(\Pi_N^\sharp(dg)(h) =\Pi_N(dg,dh)=\{g,h\}_N.\)
For a local section $g$ of $\mathcal O_{\mathcal X_N}$,
let $D_g=\Pi_N^\sharp(dg)$ be the corresponding
Hamiltonian derivation, which is a local section of
$T_{\mathcal X_N/(Z\times\operatorname{Spec}R_N)}$. 
We have \(\langle D_g,dh\rangle=D_g(h)=\{g,h\}_N,\)
and by the Poisson identity, it follows that
\begin{equation}\label{eq:hamiltonian-bracket} \begin{aligned}
 [D_g,D_h](k)&=\{g,\{h,k\}_N\}_N-\{h,\{g,k\}_N\}_N\\
 &=\{\{g,h\}_N,k\}_N=D_{\{g,h\}_N}(k),
 \end{aligned}\end{equation}
and hence $ [D_g,D_h]=D_{\{g,h\}_N}$.
These identities hold on the product charts over the regular locus of $X$ and extend across the singular locus by normality of $X$ and local triviality of $\mathcal X_N$.
Since $\Pi_N$ is vertical, $D_g$ annihilates functions pulled back from $Z$. Moreover, since $D_g$ is $R_N$-linear and $\Pi_N$
has coefficients in $\mathfrak m_N$, we have
\[D_g(\mathfrak m_N^k\mathcal O_{\mathcal X_N})  \subseteq \mathfrak m_N^{k+1}\mathcal O_{\mathcal X_N}.\]
Since $\mathfrak m_N^{N+1}=0$, it follows that $D_g^{N+1}=0$, and hence
\[  \exp(D_g)=\sum_{k=0}^N\frac{D_g^k}{k!} \]
defines an automorphism of $\mathcal O_{\mathcal X_N}$ over $R_N$ which preserves the morphism to $Z$ and induces the identity on the central fiber.
Similarly, we have
\[  \{\mathfrak m_N^k\mathcal O_{\mathcal X_N},    \mathfrak m_N^\ell\mathcal O_{\mathcal X_N}\}_N  \subseteq  \mathfrak m_N^{k+\ell+1}\mathcal O_{\mathcal X_N}. \]
Thus $\mathcal O_{\mathcal X_N}$, endowed with the Poisson bracket, is a sheaf of nilpotent Lie algebras. By the Baker--Campbell--Hausdorff formula (see \cite[Theorem~2.3 and the subsequent discussion]{Man11}), the operation
\[  g*_Nh:=g+h+\frac12\{g,h\}_N+\cdots \]
defines a group structure on its local sections.
The sum is finite by nilpotence, the identity element is zero, and the inverse of $g$ is $-g$.
Since the assignment $g\mapsto D_g$ is a Lie algebra homomorphism by \eqref{eq:hamiltonian-bracket},
we have
\[ D_{g*_Nh}=D_g+D_h+\frac12[D_g,D_h]+\cdots.\]
Hence, by the Baker--Campbell--Hausdorff formula,
\begin{equation}\label{eq:hamiltonian-exponential} \exp(D_{g*_Nh})=\exp(D_g)\exp(D_h).\end{equation}
Note that every local section $c$ of the locally constant sheaf $\underline{R_N}=\mathbb C_X\otimes_{\mathbb C}R_N  \subseteq\mathcal O_{\mathcal X_N} $
satisfies $dc=0$ and hence $\{c,g\}_N=0$ for any
local section $g$ of $\mathcal O_{\mathcal X_N}$.
In particular, $\underline{R_N}$ is contained in
the centre of the Lie algebra
$(\mathcal O_{\mathcal X_N},\{-,-\}_N)$ and $D_c=0$.

\medskip
\noindent
{\it Step 3. Construction of the formal deformation.}

Choose a finite open Stein cover $\mathcal V=\{V_i\}$ of $X$ refining the above covers, on which $\omega$ has local potentials $\phi_i$. We may assume that each overlap $V_i\cap V_j$ is Stein and \eqref{eq:constant-correction} holds. With the above notation we have
\[  \varphi_j-\varphi_i=\operatorname{Re}g_{ij},\qquad  \alpha_{ij}=\tfrac12\,dg_{ij},\qquad  g_{ij}+g_{jk}-g_{ik}\in\mathbb C_X . \]

For each $N\geq0$, we will construct sections
\[  H_{ij,N}\in  H^0(V_i\cap V_j,\mathcal O_{\mathcal X_N}) \]
such that $H_{ji,N}=-H_{ij,N}$, $H_{ii,N}=0$,
and
\begin{equation}\label{eq:constant-bch-defect}  C_{ijk,N}:=  H_{ij,N}*_NH_{jk,N}*_N(-H_{ik,N})  \in\underline{R_N}. \end{equation}

For $N=0$, the Poisson bracket is zero and the group operation $*_0$ is ordinary addition. We set $H_{ij,0}=g_{ij}/2$ for all $i,j$, thus $H_{ji,0}=-H_{ij,0}$ and $H_{ii,0}=0$.
Then $dH_{ij,0}=\alpha_{ij}$, and since $\ast_0$ is ordinary addition, we have
\[ C_{ijk,0}=H_{ij,0}+H_{jk,0}-H_{ik,0}\in\mathbb C_X. \]

Suppose now that the $H_{ij,N}$ have been constructed and let \(I=\ker(R_{N+1}\longrightarrow R_N)=\mathfrak m^{N+1}_{N+1}. \)
Note that $\mathfrak m_{{N+1}}I=0$, and so we may regard $I$ as a finite-dimensional complex vector space.
Since $\mathcal X_{N+1}$ is a locally trivial deformation, there is a short exact sequence
\begin{equation}\label{eq:hamiltonian-small-extension}  0\longrightarrow\mathcal O_X\otimes I  \longrightarrow\mathcal O_{\mathcal X_{N+1}}  \longrightarrow\mathcal O_{\mathcal X_N}  \longrightarrow0. \end{equation}
Since the intersections $V_i\cap V_j$ are Stein, the sections $H_{ij,N}$ lift to sections
\(\widetilde H_{ij}\in  H^0(V_i\cap V_j,\mathcal O_{\mathcal X_{N+1}}). \)
Choose such lifts for $i<j$ and set $\widetilde H_{ji}=-\widetilde H_{ij}$ and $\widetilde H_{ii}=0$.

For simplicity, write $*$ for the
Baker--Campbell--Hausdorff operation on
$\mathcal O_{\mathcal X_{N+1}}$ and set
\[  \widetilde C_{ijk}  =  \widetilde H_{ij}*\widetilde H_{jk}*  (-\widetilde H_{ik})\qquad{\rm so \ that}\qquad \widetilde C_{ijk} *  \widetilde H_{ik} =  \widetilde H_{ij}*\widetilde H_{jk}, \]where we use associativity of the BCH product and the identity $(-\widetilde H_{ik})*\widetilde H_{ik}=0$.
By construction, the reduction of $\widetilde C_{ijk}$ modulo $I$ is locally constant.
We claim that $\widetilde C_{ijk}$ is central for the Poisson bracket on $\mathcal O_{\mathcal X_{N+1}}$.
Indeed, since $\mathfrak m_{N+1}I=0$, we have
\[  \{\mathcal O_X\otimes I,\mathcal O_{\mathcal X_{N+1}}\}_{N+1}  =0. \]
Choose a $\mathbb C$-linear splitting $\sigma:R_N\to R_{N+1}$ of the reduction map and set $c_{ijk}:=\sigma(C_{ijk,N})$. Then $c_{ijk}$ is a locally constant lift of $C_{ijk,N}$.
Since $\widetilde C_{ijk}$ and $c_{ijk}$ have the same reduction modulo $I$, their difference
\(b_{ijk}:=\widetilde C_{ijk}-c_{ijk}\)
is a section of $\mathcal O_X\otimes I$.
Since locally constant sections are central and $\mathfrak m_{N+1}I=0$, both $b_{ijk}$ and $c_{ijk}$ are central. Hence $\widetilde C_{ijk}$ is central for the Poisson bracket, i.e.,
\(\{\widetilde C_{ijk},g\}_{N+1}=0 \) for every local section $g$ of $\mathcal O_{\mathcal X_{N+1}}$.
Consequently,
\[ \widetilde C_{ijk}*g =g*\widetilde C_{ijk} =\widetilde C_{ijk}+g. \]

Computing the product $\widetilde H_{ij}*\widetilde H_{jk}* \widetilde H_{k\ell}$ in two ways using associativity and the definition of $\widetilde C_{ijk}$, and cancelling $\widetilde H_{i\ell}$ on the right, we obtain
\[ \widetilde C_{ijk}*\widetilde C_{ik\ell} = \widetilde H_{ij}*\widetilde C_{jk\ell}* (-\widetilde H_{ij})*\widetilde C_{ij\ell}.\]
Since the $\widetilde C_{ijk}$ are central, all commutator terms vanish, and the preceding  equality reduces to
\begin{equation}\label{eq:central-defect-cocycle}  \widetilde C_{ijk}+\widetilde C_{ik\ell}  =  \widetilde C_{jk\ell}+\widetilde C_{ij\ell}. \end{equation}
In particular, the $\widetilde C_{ijk}$ form an additive \v Cech $2$-cocycle.

Reducing (3.6) modulo \(I\) gives \(\delta C_N=0\), where \(C_N=(C_{ijk,N})\). Since \(\sigma\) is \(\mathbb C\)-linear, \(\delta c=\sigma(\delta C_N)=0\). Thus \(b=\widetilde C-c\) is a Čech \(2\)-cocycle with coefficients in \(\mathcal O_X\otimes I\). 
By \eqref{eq:constant-correction}, there exist
\(k\in\check C^1(\mathcal V,\mathcal O_X\otimes I)\),  \(\gamma\in\check Z^2(\mathcal V,\mathbb C_X\otimes I) \)
such that \(b+\delta k=\gamma. \)
As usual, we extend the cochain $k$ to all ordered pairs by setting $k_{ji}=-k_{ij}$ and $k_{ii}=0$.
 Set
\[  H_{ij,N+1}=\widetilde H_{ij}+k_{ij}. \]
Since the $k_{ij}$ have coefficients in $I$ and
$\mathfrak m_{N+1}I=0$, they are central for the Poisson
bracket, and so we have
\[ \begin{aligned}  C_{ijk,N+1}  &=  H_{ij,N+1}*H_{jk,N+1}*(-H_{ik,N+1})= \widetilde C_{ijk}+k_{ij}+k_{jk}-k_{ik}\\  &= c_{ijk}+b_{ijk}+(\delta k)_{ijk}= c_{ijk}+\gamma_{ijk}.\end{aligned}
\]
In particular, $C_{ijk,N+1}$ is locally constant.
Moreover, since the $k_{ij}$ have coefficients in $I$, the sections $H_{ij,N+1}$ reduce to $H_{ij,N}$. This completes the induction.

We now set \(G_{ij,N}:=\exp(D_{H_{ij,N}}),\) where $D_{H_{ij,N}}$ is the relative vertical Hamiltonian vector field given by \(D_{H_{ij,N}}(g)=\{H_{ij,N},g\}_N. \)
By equations \eqref{eq:hamiltonian-exponential} and \eqref{eq:constant-bch-defect}, we see that the $G_{ij,N}$ satisfy the nonabelian \v Cech cocycle condition
\[  G_{ij,N}G_{jk,N}G_{ik,N}^{-1}  =  \exp(D_{C_{ijk,N}})  =  \operatorname{id}. \]

 Gluing the restrictions $\mathcal X_N|_{V_i}$ via the automorphisms $G_{ij,N}$, we obtain a locally trivial deformation $\mathcal Y_N$ of $X$ over $\operatorname{Spec}R_N$. 
Since the gluing automorphisms are over $Z$, the morphism $f$ extends to a morphism, which by abuse of notation we denote by
\[ F_N\colon \mathcal Y_N\longrightarrow Z.\]

The compatibility of the $H_{ij,N}$ with
reduction of the parameter algebras implies
that
\[ \mathcal Y_{N+1}\times_{\operatorname{Spec}R_{N+1}}  \operatorname{Spec}R_N\simeq \mathcal Y_N \]
and that $F_{N+1}$ restricts to $F_N$.

Passing to the inverse limit, we obtain a formal locally trivial deformation of $X$ over
\[  \operatorname{Spf}  \mathbb C[[u_1, \ldots,u_a,t_1,\ldots,t_h]] \]
together with a compatible formal morphism to $Z$ extending $f$.

We compute its Kodaira--Spencer map. On the locus $t_1=\cdots=t_h=0$, the Poisson tensor $\Pi _N$ vanishes and hence all the Hamiltonian derivations vanish. Thus the restriction of the formal deformation to this locus is the formal completion of the translation family constructed in Step~1.

For $N\geq1$, we have 
\[\Pi_N\equiv\sum_{\ell=1}^h t_\ell P_\ell\pmod{(u,t)^2},\qquad
 H_{ij,N}\equiv H_{ij,0}\pmod{(u,t)},\qquad H_{ij,0}=\tfrac12g_{ij}.
\]
Consequently,
\[ D_{H_{ij,N}} \equiv \sum_{\ell=1}^h t_\ell P_\ell^\sharp(dH_{ij,0}) \pmod{(u,t)^2}\]
and hence
\[ G_{ij,N} \equiv \operatorname{id}  +\sum_{\ell=1}^h t_\ell P_\ell^\sharp(\alpha_{ij})  \pmod{(u,t)^2}.\]
It follows that the Kodaira--Spencer image of $\partial/\partial t_\ell$ is represented, up to the convention for transition maps, by the cocycle $\{P_\ell^\sharp(\alpha_{ij})\}$.
Thus the image of the Kodaira--Spencer map
contains the images of the classes
\[  P_\ell^\sharp\kappa\in H^1(X,T_{X/Z})\]
in $H^1(X,T_X)$, as well as the translation directions.

\medskip
\noindent
{\it Step 4. Analytic realization.}

It remains to construct an analytic locally
trivial deformation with the same first-order
deformation and with a morphism to the fixed
base $Z$.
Let
\( \mathcal V\longrightarrow(D,0) \)
be a miniversal locally trivial deformation of $X$, whose existence follows from \cite[Corollary~(0.3)]{FK87} (see also \cite[Theorem~2.23]{BGL22}). Its Kodaira--Spencer map induces an isomorphism \(T_0D\simeq H^1(X,T_X).\)

Consider the relative Douady space of $\mathcal V\times Z\to D$ and let $(B,0)$ be its germ at the point corresponding to the graph $\Gamma_f\subseteq X\times Z$ of $f$. 
By the relative Douady theorem \cite[Th\'eor\`eme~2, p.~452]{Pou69}, there is a universal flat family
\[ \mathcal G\subseteq\mathcal V_B\times Z, \qquad \mathcal V_B=\mathcal V\times_D B,\]
whose central fiber is $\Gamma_f$.

Let \(p\colon\mathcal G\to\mathcal V_B\) be the restriction of the first projection. Since $p$ is a proper morphism between flat proper families over $B$ inducing an isomorphism on the central fiber, it is an isomorphism after shrinking $B$, by upper semicontinuity of fiber dimension and Nakayama's lemma.
Consequently, $\mathcal G$ is the graph of a morphism \(F_B\colon\mathcal V_B\longrightarrow Z \) extending $f$.

By formal versality of $\mathcal V\to D$, we may choose compatible classifying morphisms
\(\psi_N:{\rm Spec} (R_N)\longrightarrow D \)
and compatible isomorphisms
\[ \theta_N:\mathcal  Y_N\xrightarrow{\sim}\mathcal V\times_D{\rm Spec} (R_N).\]
To see this, suppose that $\psi_N$ and $\theta_N$ have already been constructed. Set
\[A=R_N,\qquad A'=R_{N+1},\qquad C=\mathcal O_{D,0}/\mathfrak m_{D,0}^{N+2},\]
and let $D'={\rm Spec} (C)$ and $\mathcal V'=\mathcal V\times_D D'$.
Using $\theta_N$, we may glue $\mathcal V'$ and $\mathcal Y_{N+1}$ along their common restriction over ${\rm Spec} (A)$ by taking the fiber product of their structure sheaves. 
The resulting deformation over ${\rm Spec}(C\times_A A')$ is locally trivial. 
Indeed, the local product trivializations can be made compatible over ${\rm Spec}(A)$ because every automorphism of the trivial deformation over $A$ restricting to the identity on the central fiber lifts to an automorphism over $A'$.

By versality, this deformation is induced by a morphism ${\rm Spec}(C\times_A A')\to D$, which factors through $D'$ since the maximal ideal of
$C\times_A A'$ has $(N+2)$-nd power zero.
Restricting to the two factors, we obtain
morphisms
\[ u:D'\longrightarrow D',\qquad v:{\rm Spec} (A')\longrightarrow D'\]
and isomorphisms (compatible with the identifications of the central fibers)
\[ \alpha:\mathcal V'\xrightarrow{\sim}u^*\mathcal V',\qquad \beta:\mathcal Y_{N+1}\xrightarrow{\sim}v^*\mathcal V'\]
such that
\[ v|_{{\rm Spec} A}=u\circ\psi_N,\qquad\beta|_{{\rm Spec} A}=(\psi_N^*\alpha)\circ\theta_N.\]
Since the Kodaira--Spencer map of $\mathcal V\to D$ is an isomorphism, we have $du_0={\rm id}$, and hence $u$ is an automorphism of $D'$.
We may therefore set
\[ \psi_{N+1}=u^{-1}\circ v,\qquad \theta_{N+1}= (\psi_{N+1}^*\alpha)^{-1}\circ\beta.\]
By construction, $\psi_{N+1}$ and $\theta_{N+1}$ restrict to $\psi_N$ and $\theta_N$, respectively.
This completes the induction.

Via the compatible isomorphisms \(\theta_N\colon \mathcal Y_N\xrightarrow{\sim}
 \mathcal V\times_D\operatorname{Spec}R_N, \)
the morphisms $F_N$ induce compatible morphisms
\(F_N\circ\theta_N^{-1}\colon  \mathcal V\times_D\operatorname{Spec}R_N  \longrightarrow Z. \)
Their graphs define compatible morphisms
$\operatorname{Spec}R_N\to B$.
Passing to the inverse limit, we obtain a formal morphism
\[  \widehat\psi\colon  \operatorname{Spf}\mathbb C[[u,t]]  \longrightarrow(B,0). \]

Choose a local embedding of $(B,0)$ into a finite-dimensional smooth analytic germ. The formal morphism $\widehat\psi$ is then a formal solution of finitely many convergent analytic equations defining $B$. 
By Artin's approximation theorem \cite[Theorem~(1.2), with $c=2$]{Art68}, there exists a convergent solution with the same first-order Taylor expansion.
We thus obtain a holomorphic morphism
\[  \psi\colon(S,0)\longrightarrow(B,0),  \qquad   (S,0)=(\mathbb C^{a+h},0), \]
whose first jet agrees with that of
$\widehat\psi$.

Pulling back the universal family $\mathcal V_B\to B$ and its morphism $F_B$ to $Z$, we obtain a locally trivial deformation
\[ \pi\colon\mathcal X\longrightarrow(S,0) \] and a morphism $F\colon\mathcal X\to Z$ extending $f$. 
 Since $\psi$ and $\widehat\psi$ have the same first jet, the Kodaira--Spencer map of $\pi$ has the prescribed translation and Poisson directions. This proves the proposition.
\end{proof}

\section{The relative period map}\label{sec:period}

We use the notation of Theorem~\ref{thm:relative-approximation} and write $\omega$ for the chosen K\"ahler class and $\kappa$ for its image in $H^1(X,\Omega_X^{[1]})$.  
Contraction with $\kappa$ defines a homomorphism
\[ c_\kappa\colon H^1(X,T_X)\longrightarrow H^2(X,\mathcal O_X). \]
In this section we will prove surjectivity of this homomorphism up to classes pulled back from $Z$. We will then show that this relative surjectivity guarantees algebraic approximation.
\subsection{Surjectivity of the relative cup product map}

\begin{lemma}\label{lem:relative-surjectivity}
Let $V\subseteq H^1(X,T_X)$ be the vector subspace generated by deformations corresponding to $H^1(Z,f_*T_{X/Z})$ and the classes $P^\sharp\kappa$, where $P\in H^0(X,\mathcal T_f^{[2]})$.
Then the composition
\[V\xrightarrow{c_\kappa} H^2(X,\mathcal O_X) \longrightarrow H^2(X,\mathcal O_X)/f^*H^2(Z,\mathcal O_Z)\]
is surjective. \end{lemma}

\begin{proof}
Let $G^\bullet$ be the filtration on $H^2(X,\mathcal O_X)$ induced by the Leray spectral sequence for $f$.
Since $f_*\mathcal O_X=\mathcal O_Z$, we have

\[
 G^2={\rm im}\bigl(H^2(Z,\mathcal O_Z)\longrightarrow H^2(X,\mathcal O_X)\bigr),\qquad G^1=\ker\bigl(H^2(X,\mathcal O_X)
 \longrightarrow H^0(Z,R^2f_*\mathcal O_X)\bigr),
\]
where the latter map is the natural edge morphism.
We let $\mathcal A=f_*T_{X/Z}$ and $K=Rf_*\mathcal O_X$.
The class $\kappa$ induces, via the natural pairing $T_{X/Z}\otimes\Omega_X^1\to\mathcal O_X$, a morphism \(T_{X/Z}\longrightarrow\mathcal O_X[1] \) in the derived category of $\mathcal O_X$-modules.
Applying $Rf_*$ and composing with $\mathcal A\to Rf_*T_{X/Z}$ gives
\begin{equation}\label{eq:leray-splitting}   \mathcal A[-1]\longrightarrow K. \end{equation}
On degree-one cohomology sheaves this is the isomorphism $C_1\colon\mathcal A\to R^1f_*\mathcal O_X$ of Lemma~\ref{lem:vertical-contraction}, and so the induced map \(H^1(C_1):H^1(Z,\mathcal A) \xrightarrow{\sim}H^1(Z,R^1f_*\mathcal O_X)\) is also an isomorphism.  The induced map on hypercohomology in degree two is the composition
\[  H^1(Z,f_*T_{X/Z}) \xrightarrow{\mathrm{KS}_{\rm tr}}  H^1(X,T_X) \xrightarrow{c_\kappa} H^2(X,\mathcal O_X),\]
where $\mathrm{KS}_{\rm tr}$ denotes the Kodaira--Spencer map of the translation family
constructed in Proposition~\ref{prop:translation-poisson}. 

Since $\mathcal A[-1]$ has cohomology concentrated in degree one, namely $\mathcal H^1(\mathcal A[-1])=\mathcal A$, its hypercohomology spectral sequence degenerates at $E_2$.
By functoriality of the induced filtrations,
the image of
\(H^1(Z,\mathcal A)\longrightarrow H^2(X,\mathcal O_X) \) is contained in $G^1$.
Moreover, since the induced map
\[  H^1(Z,\mathcal A)\longrightarrow  E_2^{1,1}=H^1(Z,R^1f_*\mathcal O_X) \]
is an isomorphism, by compatibility with the differentials, we have $d_2^{1,1}=0$.
All other differentials entering or leaving $E_r^{1,1}$ vanish for degree reasons.
Thus \(E_2^{1,1}=E_\infty^{1,1}\simeq G^1/G^2, \) and the induced map
$H^1(Z,f_*T_{X/Z})=H^1(Z,\mathcal A)\to G^1/G^2$ is an isomorphism.

Since $C_2:f_*\mathcal T_f^{[2]}\longrightarrow R^2f_*\mathcal O_X$ is an isomorphism, then so is \(H^0(C_2):H^0(Z,f_*\mathcal T_f^{[2]})\longrightarrow H^0(Z,R^2f_*\mathcal O_X).\) Choose a basis $P_1,\ldots,P_h$ of $H^0(X,\mathcal T_f^{[2]})$.
Since $C_2$ is an isomorphism, the classes $C_2(P_1),\ldots,C_2(P_h)$ form a basis of $H^0(Z,R^2f_*\mathcal O_X)$.
By compatibility of cup product and contraction, the image of $c_\kappa(P_i^\sharp\kappa)\in H^2(X,\mathcal O _X)=G^0$ under the edge morphism $H^2(X,\mathcal O _X)\to H^0(Z,R^2f_*\mathcal O _X)$ is a nonzero scalar multiple of $C_2(P_i)$.
In particular, the edge morphism is surjective and the classes $c_\kappa(P_i^\sharp\kappa)$ generate $G^0/G^1$.
As observed above, the image of $H^1(Z,f_*T_{X/Z})$ under the composition of the Kodaira--Spencer map and $c_\kappa$ generates $G^1/G^2$.
Together, these classes generate \(G^0/G^2=  H^2(X,\mathcal O_X)/f^*H^2(Z,\mathcal O_Z), \) as required.
\end{proof}

\subsection{The cohomology of the base}

\begin{lemma}\label{lem:rational-base}
The variety $Z$ has rational singularities.  Consequently $H^2(Z,\mathbb Q)$ has a natural pure Hodge structure, and pullback to a compact K\"ahler resolution of $X$ respects that structure.
\end{lemma}

\begin{proof}

Let $b\colon Z'\to Z$ be a projective resolution and let $W$ be a projective resolution of the main component
of $X\times_Z Z'$. We have a commutative diagram
\[ \begin{array}{ccc}  W&\xrightarrow{g}&Z'\\  {\scriptstyle p}\downarrow&&\downarrow{\scriptstyle b}\\  X&\xrightarrow{f}&Z. \end{array} \]
We first show that $Z$ has rational singularities.
Let $U\subseteq Z$ be a Stein open subset and set $Z'_U=b^{-1}(U)$ and $W_U=(f\circ p)^{-1}(U)$.
Since $X$ has rational singularities, by the Leray spectral sequence, we have \(H^i(W_U,\mathcal O_W)\simeq H^0(U,R^if_*\mathcal O_X). \)
We claim that the pullback \(g^*\colon H^i(Z'_U,\mathcal O_{Z'})\longrightarrow H^i(W_U,\mathcal O_W) \) is injective. 
Indeed, let $\eta$ be a K\"ahler form on $W$ and set $d=\dim W-\dim Z'$. 
Using Dolbeault cohomology, the projection formula gives \(g_*(\eta^d\wedge g^*\alpha) =g_*(\eta^d)\alpha=c\alpha,\) where $c>0$ is the volume of a general fiber of $g$.
Thus $c^{-1}g_*(\eta^d\wedge-)$ defines a left inverse to $g^*$.

For $i>0$, every class in $H^i(Z'_U,\mathcal O_{Z'})$ restricts to zero over sufficiently small Stein open subsets of $U$ over which $b$ is an isomorphism. 
Its pullback therefore corresponds to a section of $R^if_*\mathcal O_X$ which vanishes on a dense open subset of $U$.
Since $R^if_*\mathcal O_X$ is torsion-free by Lemma~2.1, this section is zero. 
By the injectivity of $g^*$, we conclude that
\[  H^i(Z'_U,\mathcal O_{Z'})=0 \qquad\text{for all }i>0.\]
Since $U$ is Stein, it follows that $R^ib_*\mathcal O_{Z'}=0$ for all $i>0$.
Thus $Z$ has rational singularities.

By \cite[Lemma~2.1 and Corollary~2.3]{BL21}, $H^2(Z,\mathbb Q)$ carries a pure Hodge structure of weight two, the pullback \(b^*\colon H^2(Z,\mathbb Q)\longrightarrow H^2(Z',\mathbb Q) \) is an injective morphism of Hodge structures, and $H^{0,2}(Z)\simeq H^2(Z,\mathcal O_Z)$.

Let $\mu\colon V\to X$ be any compact K\"ahler resolution of $X$. 
Resolving the meromorphic map $V\dashrightarrow Z'$ induced by $f\circ\mu$, we obtain a projective modification $\nu\colon\widetilde V\to V$ and a holomorphic map $q\colon\widetilde V\to Z'$ such that \(b\circ q=f\circ\mu\circ\nu.\)
Since $\widetilde V$ is also a compact K\"ahler manifold, the pullback maps $q^*$ and $\nu^*$ are morphisms of Hodge structures. 
Moreover, $\nu^*$ is injective since $\nu$ is bimeromorphic.
The identity \(\nu^*\circ(f\circ\mu)^*=q^*\circ b^* \) and the injectivity of $\nu^*$ now imply that
\((f\circ\mu)^*\colon H^2(Z,\mathbb Q) \longrightarrow H^2(V,\mathbb Q) \) is a morphism of Hodge structures, as required.

\end{proof}

\subsection{A relative approximation criterion}

\begin{proposition}\label{prop:relative-criterion}
Let $\pi\colon\mathcal X\to(S,0)$ be a locally trivial deformation of $X$ over a smooth germ, and let $F\colon\mathcal X\to Z$ extend $f$.  
Suppose that the composite
\begin{equation}\label{eq:relative-criterion} T_0S\xrightarrow{\mathrm{KS}}H^1(X,T_X) \xrightarrow{c_\kappa}H^2(X,\mathcal O_X) \longrightarrow H^2(X,\mathcal O_X)/f^*H^2(Z,\mathcal O_Z)\end{equation}
is surjective.  
Then $\pi$ is a strong algebraic approximation after shrinking $S$.
\end{proposition}

\begin{proof}
Choose a functorial projective resolution and its simultaneous locally trivial extension $\mu\colon\mathcal V\to\mathcal X$ (see \cite[Theorem~2.0.1]{Wlo09} and \cite[Corollary~2.27]{BGL22}).
It can be obtained by successive blowups and carries a relatively ample line bundle. 
After shrinking $S$, $v=\pi\circ \mu\colon\mathcal V\to S$ is a smooth proper family of compact K\"ahler manifolds.  
Write $V_s=v^{-1}(s)$ and $g_s=F_s\circ \mu_s\colon V_s\to Z$. 
Since $g_0$ is surjective, we may assume that $g_s:V_s\to Z$ is also surjective for every $s\in S$.

After trivializing the local system $R^2v_*\mathbb Q$ on a small ball, the subspace
\[        B=\operatorname{im}\bigl(g_s^*\colon H^2(Z,\mathbb Q) \to H^2(V_s,\mathbb Q)\bigr) \]
is independent of $s$.  
 By Lemma~\ref{lem:rational-base}, $H^2(Z,\mathbb Q)$ is pure, and the argument at the end of its proof applies to each $g_s$, so $g_s^*$
is a morphism of Hodge structures. Its image is therefore a constant
subvariation, with $(0,2)$-part $g_s^*H^2(Z,\mathcal O_Z)$. Thus
\[Q_s^{0,2}=H^2(V_s,\mathcal O_{V_s})/g_s^*H^2(Z,\mathcal O_Z) \]
is the $(0,2)$ quotient bundle of a variation of Hodge structure.
For a fixed class $a\in H^2(V_0,\mathbb R)$, set
\[ \Phi(a,s):=[a_s^{0,2}]\in Q_s^{0,2},\]
where $a_s^{0,2}$ denotes the $(0,2)$-component of $a$ with respect to the Hodge decomposition of $V_s$.

For fixed $a$, the section $\Phi(a,-)$ is the image of a flat class modulo $F^1+B_{\mathbb C}$, where $F^\bullet$ is the Hodge filtration.
For $a=\mu_0^*\omega$ this section vanishes at $0$. By the infinitesimal period formula, its derivative with respect to $s$ at $0$ is given by contraction of the Kodaira--Spencer class of $v$ with $\mu_0^*\omega$, modulo classes pulled back from $Z$.

To identify this derivative with \eqref{eq:relative-criterion}, note that, in the local product charts of the simultaneous resolution, the Kodaira--Spencer cocycle on $V_0$ consists of vector fields that are $\mu_0$-related to those representing the Kodaira--Spencer class on $X$. 
Contraction with the pulled-back cocycle $\{\mu_0^*\alpha_{ij}\}$ is therefore compatible with pullback. 
Since $X$ has rational singularities, the natural map
\[  \mu_0^*\colon H^2(X,\mathcal O_X)  \xrightarrow{\sim} H^2(V_0,\mathcal O_{V_0}) \]
is an isomorphism. Under this identification, $D_2\Phi(a,0)$ coincides with \eqref{eq:relative-criterion} up to a nonzero scalar depending only on normalization conventions, and hence is surjective.

Choose the first Chern class $e$ of the restriction to $V_0$ of a $\mu$-ample line bundle.  For a sufficiently small positive rational number $\epsilon$, the class
\(a_0=\mu_0^*\omega+\epsilon e \) is K\"ahler, and the derivative just described remains surjective.
Consider the set of pairs $(a,s)\in
H^2(V_0,\mathbb R)\times S$ satisfying
\begin{equation}\label{eq:relative-incidence}  [a_s^{0,2}]=0\quad\text{in }Q_s^{0,2}. \end{equation}
The implicit function theorem implies that its solution space projects onto a neighbourhood of $a_0$ in $H^2(V_0,\mathbb R)$.  
Rational classes are dense in this real vector space.  
Hence there are parameters arbitrarily close to $0$ and rational classes $a\in H^2(V_s,\mathbb Q)$, arbitrarily close to $a_0$, satisfying \eqref{eq:relative-incidence}.  
Their $(1,1)$ parts are K\"ahler.

Extend $a_0$ to a smooth local section $\sigma(s)$ of the bundle of real $(1,1)$-classes.
After shrinking $S$, we may assume that $\sigma(s)$ is K\"ahler for every $s\in S$ and that the partial derivative
\[ D_2\Phi(\sigma(s),s):T_sS\longrightarrow Q_s^{0,2}\]
is surjective for every $s\in S$.
Thus the preceding argument applies at every point of $S$.

We show that every parameter obtained this way has projective fiber.
The rational class $a$ need not itself be of type $(1,1)$ but its remaining $(2,0)+(0,2)$ part is pulled back from the base.  
To address this issue, we follow the argument of \cite[proof of Theorem~3.1, Step~1]{CH24}.

Fix a projective resolution $b\colon Z'\to Z$.  Resolving the meromorphic map $V_s\dashrightarrow Z'$ gives a projective resolution $p\colon Y\to V_s$ and a surjection $q\colon Y\to Z'$, where $Y$ is compact K\"ahler.  
Adding to $p^*a$ a sufficiently small positive rational multiple of a $p$-ample Chern class, we obtain a rational class $\alpha$ of the form
\begin{equation}\label{eq:base-correction-input} \alpha=b_0+q^*\gamma, \end{equation}
where $b_0$ is a K\"ahler class and $\gamma\in H^2(Z',\mathbb R)$ has type $(2,0)+(0,2)$.  Put $d=\dim Y-\dim Z'$ and
\[c=q_*(\alpha^d)=q_*(b_0^d)>0,\qquad \delta=\frac{q_*(\alpha^{d+1})}{(d+1)c} \in H^2(Z',\mathbb Q), \]
where $c$ is a rational number.  By the binomial formula and the projection formula,
applied to \eqref{eq:base-correction-input}, we obtain
\[ \delta=\gamma+\delta^{1,1},\qquad \delta^{1,1}=\frac{q_*(b_0^{d+1})}{(d+1)c}.\]
Note that terms with two or more factors from the base have zero pushforward for degree reasons.  
Let $h$ be an ample integral class on $Z'$ and choose an integer $N$ such that $Nh-\delta^{1,1}$ is K\"ahler. Then
\[ \alpha-q^*\delta+Nq^*h  =b_0+q^*(Nh-\delta^{1,1})\]
is a rational K\"ahler class.  Kodaira's criterion shows that $Y$ is projective.  Therefore $X_s$ is Moishezon.

Finally, since the deformation is locally trivial, the fibers $X_s$ have rational singularities and, after shrinking $S$, the fibers are K\"ahler by \cite[Theorem~6.3]{Bin83} (see also \cite[proof of Corollary~4.3]{BGL22}).
Since a compact K\"ahler Moishezon space with rational singularities is projective by \cite[Theorem~1.6]{Nam02}, it follows that $X_s$ is projective for a dense set of parameters $s\in S$, as required.
\end{proof}

\section{Proof of the main theorem}\label{sec:proof-main}

\begin{proof}[Proof of Theorem~\ref{thm:relative-approximation}]
Choose a basis of $H^1(Z,f_*T_{X/Z})$, and choose the vertical bivectors as in Lemma~\ref{lem:relative-surjectivity}.  
By Proposition~\ref{prop:translation-poisson}, there exists a locally trivial deformation $\pi\colon\mathcal X\to(S,0)$ over a smooth germ, together with a morphism $F\colon\mathcal X\to Z$ extending $f$, such that the image of the Kodaira--Spencer map contains the above classes.
By Lemma~\ref{lem:relative-surjectivity}, the hypotheses of Proposition~\ref{prop:relative-criterion} are satisfied, and hence $\pi$ is a strong algebraic approximation.
\end{proof}

\begin{proof}[Proof of Theorem~\ref{thm:main}] By Lemma~\ref{lem:abundance-reduction}, a sufficiently divisible pluricanonical line bundle is the pullback of an ample line bundle under a contraction onto a normal projective variety.  
Apply Theorem~\ref{thm:relative-approximation} to this contraction.
\end{proof}

\begin{remark}\label{rem:canonical-fibers}
Since the approximation is locally trivial, its fibers have canonical singularities after shrinking the parameter space.  
 The construction also extends the Iitaka morphism to the fixed projective target. The line-bundle identity $\omega_X^{[m]}\simeq f^*H$ is used on the central fiber to construct the required deformation directions.
\end{remark}

\section{A log canonical counterexample}\label{sec:lc-counterexample}

In this section we will prove Theorem~\ref{thm:lc-counterexample}. The construction uses a rigid Calabi--Yau cone and two Poincar\'e bundles on a product of a torus with its dual. 

\subsection{A rigid Calabi--Yau cone}\label{sec:cone}

Let \(V\) be the smooth projective rigid Calabi--Yau threefold described in \cite[Section 1 and Section 1.3]{FG11}. If \(\zeta\) is a primitive cube root of unity and \(E=\mathbb C/\mathbb Z[\zeta]\), then $V=\widetilde{E^3}/<\zeta>$ is the quotient of the blow-up of \(E^3\) at the 27 fixed points by the induced diagonal action given by multiplication
by $\zeta$ on each factor of $E^3$. We have \(K_V\simeq\mathcal O_V\) and \(h^{1,0}(V)=h^{2,1}(V)=0\). Hodge symmetry and contraction with a nowhere-zero top form therefore give
\[   \overline{H^0(V,\Omega_V^1)} \simeq  H^1(V,\mathcal O_V)=0  \quad\text{and}\quad  H^1(V,T_V)\simeq H^1(V,\Omega_V^{2})=0. \]

Choose a sufficiently high power \(L\) of an ample line bundle on \(V\), which is very ample and normally generated, and a smooth divisor \(H\in |L|\).  We claim that  
\[ H^1(V,L^j)=0,\qquad H^1(V,T_V\otimes L^j)=0\qquad(j\in\mathbb Z). \] 
Since \(L\) is sufficiently ample, by Serre vanishing we may assume that  $H^i(V,L^j)=0$, $H^i(V,T_V\otimes L^j)=0$, and $H^i(V,\Omega_V^1\otimes L^j)=0$ for $i,j>0$. In particular we may assume that $H^1(V,L^j)=0,$ $H^1(V,T_V\otimes L^j)=0$ for integers \(j>0\). 
Since \(H^2(V,L^{-j})\) and \(H^2(V,\Omega_V^1\otimes L^{-j})\) vanish for $j<0$ and  \(K_V\simeq\mathcal O_V\), then
by Serre duality, we have $H^1(V,L^j)=0,$ $H^1(V,T_V\otimes L^j)=0$ for integers \(j<0\). The vanishing for \(j=0\) was observed above.

We temporarily work in the algebraic category.
Let
\[Q=\operatorname{Spec}\bigoplus_{j\geq 0}H^0(V,L^j) \]
be the affine cone over $(V,L)$ with vertex $o\in Q$, and let $U$ be the complement of its vertex. We claim that the vertex singularity of $Q$ is rigid. 
To see this, observe that the punctured cone \(U\) is the complement of the zero section in \(L^{-1}\), with affine projection \(p:U\to V\). 
The relative Euler field gives an exact sequence 
\[0\longrightarrow\mathcal O_U\longrightarrow T_U\longrightarrow p^*T_V\longrightarrow0 . \] 
Since $p$ is affine and
$p_*\mathcal O_U=\bigoplus_{j\in\mathbb Z}L^j$,
by the projection formula and the above vanishings,
we have
\[  H^1(U,\mathcal O_U)  =\bigoplus_{j\in\mathbb Z}H^1(V,L^j)=0,\qquad
 H^1(U,p^*T_V)  =\bigoplus_{j\in\mathbb Z}  H^1(V,T_V\otimes L^j)=0. \]
The induced long exact sequence in cohomology gives $H^1(U,T_U)=0$.
Since $Q$ is normal and affine and \(H^2_o(Q,\mathcal O_Q)\simeq H^1(U,\mathcal O_U)=0, \) we have $\operatorname{depth}\mathcal O_{Q,o}\geq 3$.
Let $T_Q^1$ denote the space of first-order infinitesimal deformations of $Q$.
By the standard cotangent cohomology calculation for cones, we have
\(T_Q^1\simeq H^1(U,T_U)=0. \)
Hence the singularity of $Q$ at its vertex is rigid. 

Analytification preserves the $T^1$ module at the vertex (see \cite[Theorem~5.4, Remark~5.4.1, and Corollary~5.5]{Har10}), and hence the corresponding analytic germ is rigid.
From now on we will work in the analytic category.

\subsection{An equivariant log canonical compactification}\label{sec:compactification}

Let \(S\) be the blow-up of \(V\times\mathbb P^1\) along the two disjoint smooth codimension-two centres \(H\times\{0,\infty\}\). 
Write \(D_+,D_-\simeq V\) for the strict transforms of the two coordinate sections and \(F_+,F_-\) for the blow-up exceptional divisors. Scaling the second factor gives a \(\mathbb C^*\)-action fixing \(D_\pm\) pointwise, with weights \(+1,-1\) on their normal line bundles \(\mathcal O_V(-H)\).
For \(a\ge4\), consider the linearized line bundle
\[ \mathcal M=p_V^*L\otimes p_{\mathbb P^1}^*\mathcal O(a) \otimes\mathcal O_S(-F_+-F_-). \]
 The global sections of $\mathcal M$ correspond to polynomials of the form
\[  s_Hc_0+t s_1+\cdots+t^{a-1}s_{a-1}+t^as_Hc_a, \]
where \(s_H\) is the section of \(L\) defining \(H\), $c_0,c_a\in\mathbb C$ and
$s_j\in H^0(V,L)$ for $1\leq j\leq a-1$. Indeed these sections must vanish along \(H\times\{0\}\) and \(H\times\{\infty\}\) so that the constant and leading coefficients vanish along \(H\).
We will call the coordinates coming from \(t^js_j\)  the \emph{degree-\(j\) block}.

\begin{lemma}\label{lem:compactification-contraction}
The system \(|\mathcal M|\) is basepoint free. Its associated morphism contracts each \(D_\pm\) to a point and has finite fibers on \(S\setminus(D_+\cup D_-)\).
\end{lemma}
\begin{proof}
Over $V\times\mathbb C^*$, the sections $ts_1$ for $s_1\in H^0(V,L)$, generate $\mathcal M$.
Since $L$ is very ample, the ratios of these sections determine the point of $V$. Comparing the sections $ts_1$ and $t^2s_1$, for a section $s_1$ which does not vanish at the given point, we also recover the coordinate $t$.

On a neighborhood of  $H\times\{0\}$, the sections corresponding to
$H^0(S,\mathcal M)$ are of the form
\[ c_0s_H+ts_1\qquad {\rm modulo}\  (s_H,t)^2. \]
Since $L$ is globally generated, these first-order terms generate the conormal bundle of $H\times\{0\}$ twisted by $L$, and hence the corresponding sections generate $\mathcal M$ along $F_+$.
Moreover, the section corresponding to the constant term $s_H$ is nowhere vanishing along $D_+$. 
The analogous assertions hold near $H\times\{\infty\}$. Thus $\mathcal M$ is globally generated.

Since $\mathcal M|_{D_\pm}\simeq\mathcal O_V$, the associated morphism contracts each of $D_+$ and $D_-$ to a point. 
These points are distinct, as is seen by considering the sections corresponding to the constant and leading terms.

On $F_+\setminus D_+$, the coordinates associated to the sections $ts_1$ determine the point of $H$, since $L$ is very ample. 
The ratio of the coordinate associated to $s_H$ to any nonzero coordinate associated to $ts_1$ then determines the point of the exceptional $\mathbb P^1$.
The analogous argument applies to $F_-\setminus D_-$.

It follows that the morphism has finite fibers on $S\setminus(D_+\cup D_-)$.
\end{proof}

Taking the Stein factorization gives an equivariant bimeromorphic morphism \(\pi:S\to F\) to a normal projective variety \(F\) that  contracts \(D_\pm\) to isolated points. The restriction of $\pi$ to $S\setminus D_\pm$ is an isomorphism (since it is finite and birational there and the target is normal). Pulling back the hyperplane bundle, we obtain an ample $\mathbb C^*$-linearized line bundle on $F$.

We claim that the contraction of $D_+$ is locally isomorphic to the blow-up of the vertex of the affine cone $Q$.
Indeed, on a neighborhood of $V\times\{0\}$, the blow-up is defined by the ideal $(s_H,t)$.
On the chart given by $t=s_H\xi$, we obtain the total space of $L^{-1}$, with $D_+$ corresponding to the zero section.
In the affine chart of the target where the coordinate corresponding to the constant term $s_H$ is nonzero, the morphism defined by $|\mathcal M|$ has coordinates
\[ \xi s_1,\quad (\xi s_H)\xi s_2,\quad \ldots,\quad (\xi s_H)^{a-2}\xi s_{a-1},\quad (\xi s_H)^a, \]
where $s_j$ varies in $H^0(V,L)$.
Since $L$ is normally generated, the degree-one
coordinates $\xi s_1$ define the contraction of the zero section of $L^{-1}$ to the vertex of $Q$.
Since all the remaining coordinates are polynomials in the degree-one coordinates, the image is isomorphic to $Q$.
As $Q$ is normal and the contraction has connected fibers, the Stein factorization does not change this affine chart.

Thus, near $D_+$, the morphism $\pi$ is isomorphic to the blow-up of the vertex of $Q$. The analogous assertion for $D_-$ follows by replacing $t$ with $t^{-1}$. We denote the two singular points of $F$ by \(o_\pm=\pi(D_\pm)\).

Let \(b:S\to V\times\mathbb P^1\) be the blow-up, \(D_0,D_\infty\) the original coordinate sections, and \(\Omega =\lambda\wedge dt/t\), where \(\lambda\) is the nowhere-zero top form on \(V\). 
The centers are smooth of codimension two and lie with multiplicity one in the respective sections. 
The blow-up formula therefore gives an equality of divisors
\[\operatorname{div}(b^*\Omega)=-b^*(D_0+D_\infty)+F_++F_-=-D_+-D_-.\]
Thus the pulled-back form has precisely these simple poles and no zeros. 
It follows that on \(F_{\rm reg}\) the form is a nowhere-zero canonical section. Let $j:F_{\rm reg}\to F$ be the inclusion. Since $F$ is normal, then \(j_*\mathcal O_{F_{\rm reg}}=\mathcal O_F\), and \(\omega_F=j_*\omega_{F_{\rm reg}}\), so the section trivializes \(\omega_F\) everywhere. We have
\(K_S=\pi^*K_F-D_+-D_- ,\) and so $F$ is log canonical with discrepancies \(-1\) along $D_\pm$. The given trivializing section on \(F_{\rm reg}\) is invariant under the scaling action.

\subsection{The twisted compact Kähler space}\label{sec:twist}

Choose a complex torus \(T\) of dimension \(g=2\) with a lattice endomorphism \(\phi\) whose characteristic polynomial is irreducible of degree \(2g\), has no real roots, and has full symmetric Galois group. For example, we may take \(p(x)=x^4+x+1\). 
We then consider the lattice \(\mathbb Z[x]/(p)\), multiplication by \(x\) for \(\phi\), and the complex structure determined by a choice of one root in every conjugate pair (see the construction of the torus in \cite[\S 3.A]{GS20}).

Put \(B=T\times T^\vee\), \(L_1=\mathcal P\), and \(L_2=(\phi,\operatorname{id})^*\mathcal P\), where \(\mathcal P\) is the Poincaré bundle. For \(i=1,2\), let \(W_i=L_i^\times\times^{\mathbb C^*}F
\to B\) be the bundle with fiber \(F\) associated with the principal bundle \(L_i^\times\) and the $\mathbb C ^*$ action. Put \(W=W_1\times_B W_2\).

Let $A$ be a sufficiently high power of the linearized ample line bundle on $F$ constructed in Section~\ref{sec:compactification}. 
The resulting equivariant embedding $F\hookrightarrow\mathbb P(H^0(F,A)^\vee)$ induces a closed embedding
\[ W_i=L_i^\times\times^{\mathbb C^*}F \hookrightarrow L_i^\times\times^{\mathbb C^*}\mathbb P(H^0(F,A)^\vee)\simeq\mathbb P_B(\mathcal E_i), \]
where $\mathcal E_i$ is the vector bundle associated to the representation of $\mathbb C^*$ on $H^0(F,A)^\vee$. Hence $W$ is a closed subspace of the fiber product of two projective
bundles over the compact K\"ahler torus $B$. This fiber product is K\"ahler. 
Locally \(W\) is a product of a smooth base and two copies of \(F\), so it is normal and log canonical. The invariant volume form on \(F\) and a volume form on \(B\) give a nowhere vanishing top form on \(W_{\rm reg}\). Pushing this forward gives \(K_W\simeq\mathcal O_W\).

Write \(\tau_B=(-1_T,1_{T^\vee})\). Both normalized Poincaré bundles above satisfy \(\tau_B^*L_i\simeq L_i^{-1}\). After normalizing each isomorphism at the origin of \(B\), this determines the isomorphism uniquely, and applying it twice gives the identity. We thus obtain an involution $\widetilde\tau_i$ of
$L_i^\times$ lifting $\tau_B$ and satisfying
\( \widetilde\tau_i(\lambda v) =\lambda^{-1}\widetilde\tau_i(v)\) for every $\lambda\in\mathbb C^*$ and $v\in L_i^\times$, where $L_i^\times$ denotes the complement of the zero section in $L_i$. 
The involution $t\mapsto t^{-1}$ of $\mathbb P^1$
interchanging $0$ and $\infty$ lifts to an involution of $S$ interchanging $D_+$ and $D_-$, and descends to an involution \(\tau_F\) of \(F\) satisfying
\( \tau_F(\lambda\cdot x)=\lambda^{-1}\cdot\tau_F(x)\) for every $\lambda\in\mathbb C^*$ and $x\in F$.
Together with the involution of $L_i^\times$, this induces an involution of $W_i$ lifting $\tau_B$. 
Taking the fiber product over $B$, we obtain an involution $\tau_W$ of $W$ (see \cite[Lemma~3.4]{GS20}).

Fix an elliptic curve $C'$ and an isogeny $q:C'\to C$ of degree two with corresponding involution $\tau_C$. Define
\[  \widehat X=W\times C',\qquad X=\widehat X/\langle\tau\rangle,\qquad  \tau:=\tau_W\times\tau_C.\]
The dimension is
\[ \dim X=\dim B+2\dim F+\dim C'=4+2\cdot4+1=13.\]
The action of $\tau$ is free because $\tau_C$ is a translation by a nonzero point of order two, and therefore $\widehat X\to X$ is finite \'etale and $X$ is compact K\"ahler, normal, and log canonical.
The trivializing volume form on $W$ is invariant under $\tau_W$ since on $B$ the determinant of $-1_T$ in complex dimension two is $1$, and both factors $\lambda\wedge dt/t$ acquire a minus sign under $\tau_F$.
Since the volume form on $C'$ is invariant under translations, the induced volume form on $\widehat X$ is invariant under $\tau$.
It follows that $\omega_X\simeq\mathcal O_X$.

\begin{lemma}\label{lem:flat-locally-trivial}
Every sufficiently small flat deformation of \(X\) is analytically locally trivial.
\end{lemma}
\begin{proof}
Since $\widehat X\to X$ is \'etale, every analytic germ of $X$ is isomorphic to the product of a smooth germ and at most two copies of the germ of $Q$ at its vertex.
The cotangent complex of a product is the direct sum of the pullbacks of the cotangent complexes of its factors, and hence the same holds for the $\mathcal T^1$ sheaves.
Since each factor is rigid, we have $\mathcal T_X^1=0$.

Let $(R,\mathfrak m)$ be the local analytic ring of the parameter space. 
At each point of $X$, the deformation germ is trivial over $\operatorname{Spec}(R/\mathfrak m^{N+1})$ for all $N\geq0$. 
Indeed, at each step the difference between a lift and the trivial lift lies in the local $T^1$ tensored with the kernel of the small extension, and this tensor product is zero. 
By \cite[Corollary~(0.2)]{FK87}, the deformation germ has a trivial locus in the base through which all these infinitesimal neighborhoods factor. Its ideal is contained in $\bigcap_{N\ge0}\mathfrak m^{N+1}=0$ by Krull's intersection theorem.
Thus the deformation is analytically locally trivial.
\end{proof}

We aim to show that $0$ is not a limit of points whose fiber is projective.  To this end, we may assume that we have a locally trivial deformation $\mathcal X_\Delta\to\Delta$ over a small
ball $\Delta$ (see the proof of \cite[Theorem~4.1]{GS20}).

Stratify $\mathcal X_\Delta$ by the connected components of its smooth locus, the smooth locus of its reduced singular locus, and the singular locus of that reduced locus. 
In the local product charts these strata are products of smooth factors with the strata $Q\setminus\{o\}$ and $\{o\}$ of each cone. 
This is a Whitney stratification. Indeed, the secant through the vertex and a smooth point of the cone lies in the tangent space at that point, and Whitney's conditions are stable under products.
Since $\mathcal X_\Delta\to \Delta $ is proper and its restriction to each stratum is a submersion, by Thom's first isotopy lemma \cite[Proposition~11.1]{Mat12}, after shrinking $\Delta$, we have a homeomorphism
\[ X\times \Delta\xrightarrow{\sim}\mathcal X_\Delta\]
over $\Delta$ that preserves strata and extends the identity on the central fiber.
The \'etale double cover $\widehat X\to X$ induces a topological double cover of $\mathcal X_\Delta$.
Endowing it with the unique analytic structure for which the covering map is \'etale, we obtain a locally trivial deformation $\widehat{\mathcal X}\to\Delta$ of $\widehat X$ with involution $\tau$. The lifted topological trivialization is $\tau$-equivariant and preserves the lifted strata and their closures. If a fiber $X_s$ is projective, then its \'etale double
cover $\widehat X_s$ is also projective.

\subsection{Recovering the Poincaré classes}\label{sec:classes}

The aim of this section is to recover the two Poincaré classes from certain exceptional line bundles that persist in locally trivial deformations. Using integration along the fibers, we will show that these classes remain of type $(1,1)$ for every projective fiber of the deformation.

There are four irreducible components of the reduced singular locus of \(\widehat X\), two from each \(F\)-factor. Let $\Sigma_1$ and $\Sigma_2$ be the two irreducible
components of the singular locus corresponding to
the singular point $o_+$ in the first and second
factors, respectively. Since $o_+$ is fixed by the $\mathbb C^*$-action on $F$, it determines a canonical section of each bundle $W_i\to B$.
Consequently, the intersection of $\Sigma_1$ and $\Sigma_2$ is the image of the corresponding section of $\widehat X\to B\times C'$, and hence
\[ B_0:=\Sigma_1\cap\Sigma_2\simeq B\times C'. \]
Blow up the ideal of the reduced subspace $\Sigma_1$
and then the pullback of the ideal of $\Sigma_2$.
Locally near $B_0$, this amounts to blowing up the
vertices of the two cone factors. Let $G_1$ and $G_2$
be the corresponding exceptional divisors, which
are smooth near their intersection
$Y_0:=G_1\cap G_2$.
Since the $\mathbb C^*$-action fixes the exceptional
divisors of the cone blow-ups pointwise, we have
\[
 Y_0\simeq B_0\times V\times V
\qquad {\rm over}\ B_0.\]

Let $d=\dim V$ and denote by $a_i\in H^2(Y_0,\mathbb Q)$ the pullback of $c_1(L)$ under the projection onto the $i$-th factor of $V\times V$. 
 Similarly, denote
by $\ell_i\in H^2(B_0,\mathbb Q)$ the pullback of $c_1(L_i)$ under the projection $B_0\to B$. 
We also denote by $\ell_i$ its pullback to $Y_0$. 
Recall from \S\ref{sec:compactification} that the $\mathbb C^*$-action on the normal line bundles has weights $\pm1$. It follows that
\[ n_i:=c_1(\mathcal O(G_i)|_{Y_0})=-a_i+\epsilon_i\ell_i,\qquad \epsilon_i\in\{1,-1\}. \]
Let \(g_0:Y_0\to B_0\), then fiberwise integration gives 
\[ (g_0)_*(n_1^{d+1}n_2^d) =(d+1)\left(\int_V c_1(L)^d\right)^2\epsilon_1\ell_1,\qquad (g_0)_*(n_1^dn_2^{d+1}) =(d+1)\left(\int_V c_1(L)^d\right)^2\epsilon_2\ell_2.\] 
Indeed, only the terms of degree $d$ in each of $a_1$ and $a_2$ contribute to the fiber integrals.
Since $L$ is ample, the resulting coefficients of $\ell_1$ and $\ell_2$ are nonzero.

\medskip
\noindent
{\it Extension to nearby fibers.}
The smooth locus of the reduced singular locus of $\widehat X$ has four connected components, whose closures are the four irreducible components of $\operatorname{Sing}(\widehat X)$.
Since the topological trivialization of the family preserves the strata and their closures, each $\Sigma_i$ extends to a closed subspace $\mathcal S_i\subseteq\widehat{\mathcal X}$.
In the local product charts of the deformation, these subspaces are precisely the reduced analytic subspaces obtained by fixing the vertex in the corresponding cone factor. 
In particular, the $\mathcal S_i$ are analytic subspaces and are locally trivial over the parameter space.
Let $\mathcal B=\mathcal S_1\cap\mathcal S_2$ and let $B_s=\mathcal B|_s$. By the local product description, $\mathcal B$ is smooth and proper over the parameter space, with central fiber $B_0=B\times C'$.

By blowing up the ideal of $\mathcal S_1$ and then the pullback of the ideal of $\mathcal S_2$, we obtain relative exceptional divisors $\mathcal G_1$ and $\mathcal G_2$.
Let $G_{i,s}$ denote the restriction of $\mathcal G_i$ to the fiber over $s$.
By the local product description, the intersections
\[  Y_s:=G_{1,s}\cap G_{2,s} \]
form a smooth proper family, and the induced morphisms $g_s\colon Y_s\to B_s$ are smooth and proper.
We set
\(n_{i,s}:=c_1(\mathcal O(G_{i,s})|_{Y_s}). \)
Since the exceptional line bundles extend over
the family and integration along the fibers is
compatible with the Gauss--Manin connection, it follows that the classes
\[  (g_s)_*(n_{1,s}^{d+1}n_{2,s}^d)  \quad\text{and}\quad(g_s)_*(n_{1,s}^dn_{2,s}^{d+1}) \]
are flat sections of the local system
$H^2(B_s,\mathbb Q)$.

The trivialization of this local system agrees
with that induced by the stratum-preserving
topological trivialization of the family.
Thus, under the resulting identifications
\[
 H^2(B_s,\mathbb Q)\simeq H^2(B_0,\mathbb Q),
\]
the above classes are the same nonzero rational
multiples of $\ell_1$ and $\ell_2$, respectively,
as on the central fiber.

\medskip
\noindent
{\it Projective fibers.}
Suppose that $X_s$ is projective. Then its
\'etale double cover $\widehat X_s$ is also
projective. By GAGA \cite{Ser56}, the successive
analytic blow-ups of the two coherent ideals
are algebraic and hence projective. In particular,
$B_s$ and $Y_s$ are projective by Chow's theorem.

Since $g_s$ has relative dimension $2d$, the
Gysin map
\[
 (g_s)_*\colon H^{4d+2}(Y_s,\mathbb Q)
 \longrightarrow H^2(B_s,\mathbb Q)
\]
has Hodge bidegree $(-2d,-2d)$. Since the
$n_{i,s}$ have type $(1,1)$, it follows that
\[
 (g_s)_*(n_{1,s}^{d+1}n_{2,s}^d),
 \quad
 (g_s)_*(n_{1,s}^dn_{2,s}^{d+1})
 \in H^{1,1}(B_s).
\]
Consequently, the classes corresponding to
$\ell_1$ and $\ell_2$ under the above
identification are of type $(1,1)$ on $B_s$.
\subsection{The marked Hodge obstruction}\label{sec:obstruction}
We now assume that a nearby fiber is projective and derive a contradiction. 
We first recover the subspace corresponding to $H^1(B,\mathbb Q)$ using the first Poincar\'e class.
Using the involution \(\tau\) and the two Poincar\'e forms, we then recover a rational Hodge structure which does not admit a polarization.

Put $H=H^1(B_s,\mathbb Q)$. Since $B_0=B\times C'$ is a complex torus, the topological trivialization implies that the cup-product map
\[  \mu:\bigwedge^2 H\longrightarrow H^2(B_s,\mathbb Q) \]
is an isomorphism.
Let $e_i=\mu^{-1}(\ell_i)$ for $i=1,2$.
Since $B_s$ is projective and the $\ell_i$ have type $(1,1)$, the classes $e_i$ also have type $(1,1)$.
Contraction with $e_1$ defines a morphism of rational Hodge structures
\[\mathbb Q(-1)\otimes H^\vee\longrightarrow H, \qquad 1\otimes\lambda\longmapsto\iota_\lambda e_1. \]
Let $K_0\subseteq H$ denote its image. Under the topological identification
\(H\simeq H^1(B,\mathbb Q)\oplus H^1(C',\mathbb Q),\) the class $e_1$ corresponds to the first Poincar\'e form on $B$, which is nondegenerate
\ on $H_1(B,\mathbb Q)$ and vanishes on $H_1(C',\mathbb Q)$.
It follows that $K_0$ corresponds to $H^1(B,\mathbb Q)$.
In particular, both $e_1$ and $e_2$ belong to $\bigwedge^2 K_0$.

Since $B_s$ is projective, $K_0^\vee$ carries a polarizable rational Hodge structure of weight $-1$. Recalling that $B=T\times T^\vee$, the topological trivialization identifies its underlying rational vector space with
\[ K_0^\vee=U:=H_1(B,\mathbb Q) \simeq H_1(T,\mathbb Q)\oplus H_1(T,\mathbb Q)^\vee. \]

The involution $\tau$ determines a rational direct sum decomposition of $U$ into its eigenspaces. Note that the involution $\tau $ does not preserve $B_s$, however it induces an involution on $H^1(B_s,\mathbb Q)$
via the natural restriction isomorphism
\[  H^1(\widehat X_s,\mathbb Q)  \xrightarrow{\sim} H^1(B_s,\mathbb Q). \]
Since $S$ is obtained by blowing up $V\times\mathbb P^1$
along smooth centres, we have \(H^1(S,\mathbb Q)\simeq H^1(V,\mathbb Q)=0.\)
As the contraction $S\to F$ has connected fibers, the Leray spectral sequence gives an injection
\(H^1(F,\mathbb Q)\hookrightarrow H^1(S,\mathbb Q), \) and hence $H^1(F,\mathbb Q)=0$.
Considering the fiber bundle $W\to B$ with fiber $F\times F$, we obtain an isomorphism
\(H^1(B,\mathbb Q)\xrightarrow{\sim}H^1(W,\mathbb Q). \)
Since $\widehat X=W\times C'$ and $B_0=B\times C'$,
it follows that the restriction map
\(H^1(\widehat X,\mathbb Q)\longrightarrow H^1(B_0,\mathbb Q)\)
is an isomorphism.

The stratum-preserving topological trivialization identifies the inclusion $B_s\subseteq\widehat X_s$ with the inclusion $B_0\subseteq\widehat X$.
Consequently, the restriction map
\[  H^1(\widehat X_s,\mathbb Q)\longrightarrow  H^1(B_s,\mathbb Q) \]
is an isomorphism for every sufficiently small $s$.
If $\widehat X_s$ is projective, the restriction map is a morphism of mixed Hodge structures and, since it is an isomorphism of rational vector spaces, it is an isomorphism of mixed Hodge structures. 
In particular, its source is pure of weight one. 
Via the restriction isomorphism, the involution of $\widehat X_s$ induces an automorphism of the Hodge structure $H^1(B_s,\mathbb Q)$ (see \cite[\S 8.2]{Del74}). 

Under the topological identification, this involution is given by $\tau_B^*\oplus\tau_C^*$.
Since $K_0$ corresponds to $H^1(B,\mathbb Q)$, it is preserved by the involution.
Under the above identification, the induced Hodge involution
on $U=K_0^\vee$ is given by $(x,\xi)\mapsto(-x,\xi)$. 
Its $(-1)$-eigenspace
\(U_T:=H_1(T,\mathbb Q)\oplus\{0\}\subseteq U\) is therefore a polarizable rational Hodge substructure of $U$.

Let $E_i\in\bigwedge^2 U^\vee$ denote the class $e_i$ under the identification
\[  \bigwedge^2 K_0=\bigwedge^2 U^\vee. \]
Since these classes have type $(1,1)$, the corresponding rational alternating forms $E_i$ on $U$ are invariant under the complex structure $J$ on $U_{\mathbb R}$.

Under the identification \(U=H_1(T,\mathbb Q)\oplus H_1(T,\mathbb Q)^\vee,
\) the two Poincar\'e forms are given by
\[ \begin{aligned} E_1((x,\xi),(y,\eta))&=\eta(x)-\xi(y),\\E_2((x,\xi),(y,\eta))&=\eta(\phi x)-\xi(\phi y). \end{aligned}\]
Since $E_1$ is nondegenerate, there is a unique
endomorphism $A$ of $U$ satisfying
\[E_2(u,v)=E_1(Au,v)\]
for all $u,v\in U$. By the above formulas,
\[A(x,\xi)=(\phi x,\phi^\vee\xi),\] where $\phi^\vee(\xi)=\xi\circ\phi$.
Consequently, $A|_{U_T}=\phi$. 
Since the complex structure $J$ on $U_{\mathbb R}$ preserves both $E_1$ and $E_2$, it commutes with $A$. 
Moreover, since $U_T$ is a Hodge substructure of $U$, $J$ preserves $(U_T)_{\mathbb R}$.
The endomorphism \(\phi\) has four distinct eigenlines on \(U_T\otimes\mathbb C\). 
On each of these, \(J\) acts by \(i\) or \(-i\), with exactly two of each sign since complex conjugation interchanges the signs. 
Let $E$ be a rational $J$-invariant alternating form on $U_T$. Since $E$ is $J$-invariant, for any $x,y$ in the $i$-eigenspace of $J$ we have \(E(x,y)=E(Jx,Jy)=E(ix,iy)=-E(x,y). \)
Thus $E$ vanishes identically on this eigenspace.
Choose eigenvectors of $\phi$ defined over the splitting field of its characteristic polynomial.
Since $E$ is rational, the vanishing of $E$ on a pair of eigenlines is preserved by the Galois action.
As the Galois group acts transitively on unordered pairs of distinct eigenlines, $E$ vanishes on every such pair. Since \(E\) is alternating, its restriction to each eigenline vanishes. Hence $E=0$, contradicting
the polarizability of $U_T$.

This excludes projective fibers \(X_s\) in any sufficiently small proper flat deformation of \(X\), and proves Theorem~\ref{thm:lc-counterexample}.

\vskip.3cm

\noindent{\bf AI statement.}
The main result of this paper was obtained with the aid of ChatGPT

\end{document}